\documentclass[11pt,reqno]{amsart}
\usepackage[T1]{fontenc}
\usepackage{lmodern,amssymb}
\usepackage[expansion=false]{microtype}
\usepackage[letterpaper,hmargin=1.07in,vmargin=0.92in,headheight=14pt]{geometry}
\usepackage[unicode,hidelinks,bookmarksnumbered=true,pdfdisplaydoctitle=true,
 pdftitle={The conjugacy problem in one-relator groups},
 pdfauthor={O. Kharlampovich and A. Myasnikov}]{hyperref}
\newtheorem{major}{Theorem}

\newtheorem{thm}{Theorem}[section]
\newtheorem{prop}[thm]{Proposition}
\newtheorem{lem}[thm]{Lemma}
\newtheorem{cor}[thm]{Corollary}
\theoremstyle{definition}
\newtheorem{ex}[thm]{Example}
\numberwithin{equation}{section}
\newcommand{\Z}{\mathbb Z}
\newcommand{\Q}{\mathbb Q}
\newcommand{\gp}[1]{\langle #1\rangle}
\newcommand{\ncl}[1]{\langle\!\langle #1\rangle\!\rangle}
\newcommand{\rk}{\operatorname{rk}}
\newcommand{\Stab}{\operatorname{Stab}}
\newcommand{\Fix}{\operatorname{Fix}}
\newcommand{\Cm}{\operatorname{Comm}}
\newcommand{\BS}{\operatorname{BS}}
\newcommand{\M}{\mathcal M}
\newcommand{\D}{\mathcal D}
\allowdisplaybreaks[2]
\title[The conjugacy problem in one-relator groups]{The conjugacy problem in one-relator groups}
\author{O.~Kharlampovich}
\author{A.~Myasnikov}
\date{}
\subjclass[2020]{Primary 20F10, 20F05. Secondary 20E06, 20F67}
\keywords{One-relator groups, conjugacy problem, Magnus subgroups,
Baumslag--Solitar groups, relative hyperbolicity}
\begin{document}
\begin{abstract}
We solve the uniform conjugacy problem for finitely generated one-relator groups.
\end{abstract}
\maketitle

\section{Introduction}

Let $G$ be a group with a finite set of generators $X$. The
conjugacy problem in $G$ asks whether, given two words in
$X^{\pm1}$, one can decide if they represent conjugate elements
of $G$. We write $u\sim_G v$ if $gug^{-1}=v$ for some $g\in G$.

Magnus solved the word problem in one-relator groups in 1932
\cite{Mag32}. His argument also gives a solution of the membership
problem for the subgroups now called Magnus subgroups. The difficulty
in applying the same induction to conjugacy can already be seen in
an HNN extension. The minimum number of stable letters in a conjugator of
two elements of the base group can be arbitrarily large as the two
elements vary.

Newman solved the conjugacy problem for one-relator groups with
torsion \cite{New}. In the torsion-free case important special
cases follow from the algorithms for free-by-cyclic groups
\cite{BMMV} and ascending HNN extensions of finitely generated
free groups \cite{Logan}. Bumagin \cite[Theorem~5.18]{Bum}
proved that the conjugacy problem in a group hyperbolic relative
to a finite family of subgroups is decidable whenever it is
decidable in each of these subgroups. This applies in particular
to toral relatively hyperbolic groups, whose peripheral subgroups
are finitely generated free abelian groups. For the history of the
problem we refer to \cite{LNB}.

\begin{major}\label{main}
There is an algorithm which, given a finite one-relator presentation
$G=\gp{X\mid R}$ and two words $u,v$ in $X^{\pm1}$, decides whether
$u$ and $v$ represent conjugate elements of $G$.
\end{major}

In Sections~\ref{prelim}--\ref{application} we allow auxiliary data
to be fixed in advance. In Section~\ref{uniform} we show how to
find suitable data from the presentation alone.

In the torsion-free case we prove a stronger result. Put
$\Z^*=\Z\setminus\{0\}$. Let $u_1,\ldots,u_l$ be nonidentity elements of a torsion-free group $G$.
Consider a finite set of indices containing $1,\ldots,l$ and
a finite system of rules of the form
\begin{equation}\label{rules}
 (i,az)\ \longleftrightarrow\ (j,bz),\qquad
 a,b\in\Z^*,\qquad z\in\Z^* .
\end{equation}
Each rule specifies $i,j,a,b$ and can be applied in either direction
for any nonzero integer $z$. We say that the system \emph{describes conjugacy of
powers} of the given elements if, for $1\le i,j\le l$ and
$m,n\in\Z^*$,
\[
 u_i^m\sim_G u_j^n
 \quad\Longleftrightarrow\quad
 (i,m)\text{ and }(j,n)\text{ are connected by a finite sequence of moves}.
\]
The additional indices, if any, are auxiliary. No element of $G$
need be assigned to them.

\begin{major}\label{powersmain}
There is an algorithm which, given a finite one-relator presentation
of a torsion-free group $G$ and a finite list of words representing
nonidentity elements of $G$, constructs a finite system of rules
\eqref{rules} describing conjugacy of their powers.
\end{major}

Both the length of the list and its entries are arbitrary. For
example, in $\gp{a,t\mid t^{-1}a^2t=a^3}$ the single rule
$(1,2z)\longleftrightarrow(1,3z)$ suffices for the list consisting
of $a$. Indeed Britton reduction of a conjugacy between powers of
$a$ gives a sequence of precisely these moves. In particular the
rule gives $a^{2^k}\sim_G a^{3^k}$ for every positive integer $k$,
and any sequence realizing this conjugacy has at least $k$ moves.

As we show in Lemma~\ref{module}, connectivity is decidable.
In particular Theorem~\ref{powersmain} gives the following consequence.

\begin{cor}\label{exponents}
Given a finite one-relator presentation of a torsion-free group $G$
and two words $u,v$ in its generators, one can decide the following
questions.
\begin{enumerate}
\item[\rm(i)] Are there $m,n\in\Z^*$ such that $u^m\sim_G v^n$?
\item[\rm(ii)] Is $u$ conjugate to an element of $\gp v$?
\end{enumerate}
\end{cor}

For nonidentity inputs, in (i) one leaves both exponents free
and in (ii) one fixes the first exponent to be $1$. The identity
cases follow from torsion-freeness and the word problem. Once a conjugacy is known to exist,
a conjugator can be found by enumeration using the word problem.

\subsection{Outline of the proof}
We use two results of our paper \cite{Rel}. The first, Theorem~4.1 of that
paper, allows us to reduce the problem for a relator of primitivity rank two
to a two-generator one-relator group. It also gives the information
on Magnus subgroups needed for the local calculations in a splitting.
For relators of higher primitivity rank one has ordinary
hyperbolicity. We give the precise statements in Section~\ref{geo}.

After a suitable change of free basis and Magnus rewriting,
every two-generator one-relator group $G$ admits a presentation
\[
 \boxed{G=\gp{a,t\mid R(a_0,\ldots,a_d)=1}}.
\]
Here $a_i=t^{-i}at^i$ for $i\in\Z$ and $d\ge0$. Indeed, choose
a basis $a,t$ in which the exponent sum of $t$ in the relator
is zero. Rewrite the relator in the letters $a_i$ and cyclically
reduce it. If the resulting word is nonempty, conjugate it by
a power of $t$ so that the least index is $0$. Denote the
greatest index by $d$.

We shall be particularly interested in presentations of the form
\begin{equation}\label{G}
 G=\gp{a,t\mid U(a_1,\ldots,a_d)=V(a_0,\ldots,a_{d-1})},
\end{equation}
where $d\ge2$ and the reduced words $U,V$ involve $a_d,a_0$,
respectively. The additional requirement that the relator admit
the decomposition
\[
 R=U(a_1,\ldots,a_d)V(a_0,\ldots,a_{d-1})^{-1}
\]
is a substantial restriction.

Suppose now that $G$ is torsion-free and the original relator
is nontrivial and nonprimitive. By Lemma~\ref{band} we can choose
the basis so that $d\ge1$ and $G$ is an HNN extension of
\[
 H=\gp{a_0,\ldots,a_d\mid R(a_0,\ldots,a_d)=1}
\]
with associated Magnus subgroups
\[
 A=\gp{a_0,\ldots,a_{d-1}},\qquad B=\gp{a_1,\ldots,a_d}
\]
and isomorphism $\sigma:A\to B$ given by $\sigma(a_i)=a_{i+1}$
for $0\le i<d$. Put $J=A\cap B$. In Sections~\ref{reduction}
and~\ref{two} we consider the auxiliary group
\[
 M=\gp{A,t\mid t^{-1}\sigma^{-1}(j)t=j,\ j\in J}.
\]
The inclusion of $A$ in $G$ and the assignment $t\mapsto t$
define a homomorphism $\rho:M\to G$.

Put $C=\gp{a_1,\ldots,a_{d-1}}$, where $C=1$ if $d=1$.
By Collins's intersection theorem \cite[Theorem~2.7]{OL},
either $J=C$ or $J=C*\gp u$ with $\gp u$ infinite cyclic.
We call the intersection \emph{ordinary} in the first case and
\emph{exceptional} in the second. This gives three possibilities.
\begin{enumerate}
\item[\rm(i)] If the intersection is ordinary, then $M$ is free on $a,t$.
\item[\rm(ii)] If the intersection is exceptional and $d=1$, then $M$
is a Baumslag--Solitar group.
\item[\rm(iii)] If the intersection is exceptional and $d\ge2$, then $M$
has a presentation of the form \eqref{G}.
\end{enumerate}

By Proposition~\ref{step}, to compute the rules \eqref{rules} in
$G$ it suffices to compute them in $H$ and in $M$. The group $H$
admits a presentation with a shorter relator. In cases (i) and
(ii) the rules in $M$ are given by Lemma~\ref{freecyc} and
Proposition~\ref{cyclic}, respectively. Together with Newman's theorem for
groups with torsion, induction on the length of the relator
reduces the conjugacy
problem for finitely generated one-relator groups to the problem
of describing conjugacy of powers in groups of the form \eqref{G}.

It is the auxiliary group $M$ to which we apply the next theorem.
The original one-relator group need not admit a presentation
\eqref{G}. For instance, $\Z^2$ is a two-generator one-relator
group, whereas every group \eqref{G} contains a free subgroup
of rank $d\ge2$ by Section~\ref{twoletter}. Moreover, the homomorphism
$\rho:M\to G$ need not be injective, even when the intersection
is exceptional, as we show in Section~\ref{two}.

\begin{major}\label{twoword}
Given a presentation \eqref{G}, one can construct a finite system
of rules \eqref{rules} describing conjugacy of powers of any
given finite list of nonidentity elements.
\end{major}

We first deduce Theorems~\ref{main} and~\ref{powersmain} from
Theorem~\ref{twoword} for a fixed presentation. For the induction on the length of the
relator we use two bases of the fundamental group of a finite
subgraph of a cyclic cover. One gives the required associated
subgroups. The other gives a shorter relator for the base group.
At any given length the two-generator case is proved first.

Sections~\ref{algs}--\ref{application} are devoted to Theorem~\ref{twoword}.
Here we use the second result, Theorem~A of \cite{Rel}, which
describes a relatively hyperbolic structure in terms of
Baumslag--Solitar subgroups. The whole group may itself be peripheral (Example~\ref{example}).
We therefore give a direct analysis of the peripheral
subgroups of \eqref{G}. The main objects are the commensurability
classes of elliptic cyclic subgroups and the directed lines in
the tree of a splitting with free base. Their incidences give
graphs of groups with some noncyclic edge groups. We first give
algorithms for these graphs of groups and then prove that the
peripheral subgroups admit the required decompositions.

In Section~\ref{uniform} we complete the proofs of
Theorems~\ref{main}--\ref{twoword} by showing how to find the
peripheral subgroups needed for Theorem~\ref{twoword} and how to
carry out the calculations with Magnus subgroups uniformly.

\section{Preliminaries}\label{prelim}

The following decision procedures apply to arbitrary finite systems of rules \eqref{rules}.

\begin{lem}\label{module}
Given finitely many rules, connectivity is decidable. It is
also decidable whether a given entry is connected to some entry
with a prescribed index and arbitrary nonzero exponent.
Finally, given just two indices, one can decide whether there
are connected pairs with these indices.
\end{lem}
\begin{proof}
Include the sign in the index and take both signs of each rule,
so all exponents are positive. Let $S$ be the finite set of
primes dividing the rule coefficients. The factor of an
exponent prime to $S$ is unchanged under moves. For the first
test these factors must agree, in which case we cancel them.
For the second test remove this factor from the given exponent. In the free module
over $\Q[X_p:p\in S]$ on the signed indices, represent an entry
with positive exponent $m$ by the basis monomial $e_i\prod_{p\in S}X_p^{v_p(m)}$ after this
cancellation, where $v_p(m)$ is the exponent of $p$ in $m$. Form the submodule generated by the differences for
the rules. As a vector space it is spanned by the differences
along all edges of the graph of moves. Hence the quotient has a
vector space basis indexed by the connected components. Indeed
on each component a finitely supported sum with coefficient sum
zero is a sum of differences along finite paths. Test membership
of a difference by a module Gr\"obner basis \cite{AL}. For the
second test add the two basis vectors of the target index to the
submodule and test the starting monomial. This kills precisely
the components meeting that index. The cancelled factor can be
restored on every move.

For the last test take a path of indices ignoring coefficients
and signs. Orient each rule along this path. If its successive
coefficient pairs are $(a_j,b_j)$, $1\le j\le k$, take the
starting exponent $\prod_{j=1}^k a_j$. After $i$ moves the
exponent is $\prod_{j\le i} b_j\prod_{j>i}a_j$. Hence the path
can always be followed. The converse is immediate.
\end{proof}

We shall combine systems of rules. In doing so we always take
disjoint sets of auxiliary indices. If two lists are joined by
additional rules between their original indices, cut a path at
each use of an additional rule. Each resulting subpath has
endpoints in one of the original lists and hence has its stated
group-theoretic meaning.

For a group $H$ we call
\begin{equation}\label{mix}
                  x^m g=h y^n,\qquad (m,n)\in\Z^2,
\end{equation}
the \emph{mixed equation} for given $x,g,h,y\in H$. Solving it
means deciding emptiness and, in the nonempty case, giving one
solution and a basis of the subgroup of differences in $\Z^2$.
Indeed for a solution $(m_0,n_0)$ the full set of solutions is
\[
 (m_0,n_0)+\{(i,j)\in\Z^2\mid x^i=h y^j h^{-1}\}.
\]
Either base $x,y$ may be trivial.

For $u$ of infinite order in $H$ write
\[
 \Cm_H(\gp u)=
 \{g\in H\mid \gp u\cap g\gp u g^{-1}\ne1\}
\]
for the commensurator of $\gp u$. Thus $g$ belongs to this
subgroup if it conjugates one nonzero power of $u$ to another.
We shall need generators of such commensurators in certain
graphs of groups.

We use the normal form algorithms for graphs of groups
\cite{Serre}. Actions on trees are without inversions. For such an
action of $H$ and a vertex, edge or subtree $W$ write
$\Stab_H(W)$ and $\Fix_H(W)$ for its setwise and pointwise
stabilizers. We use $\Fix_T(u)$ for the subtree of points of a
tree $T$ fixed by $u$ when this set is nonempty. An element
is \emph{elliptic} if it fixes a vertex. Otherwise it is a
\emph{translation} along a unique line, its axis. Given membership
and rewriting in the images of the edge groups, we can reduce
and cyclically reduce paths, compute the segment between two
given vertices, and find a fixed vertex of an elliptic element
or a fundamental interval on the axis of a translation. In the
last case the axis is obtained by repeating a cyclically reduced
path. These computations only use finite paths, even when the
tree has vertices of infinite valence.

\section{Conjugacy of powers in relatively hyperbolic groups}\label{geo}

Let $H$ be a fixed finitely generated torsion-free group with
solvable word problem. Suppose $H$ is hyperbolic relative to
a finite family $\mathcal P$ of finitely generated subgroups,
one from each peripheral conjugacy class. By \cite[Theorem~1.5]{Os}, for these groups the fine graph
definition used in \cite{Rel} is equivalent to the definition by
a finite relative presentation with linear relative isoperimetric
inequality. We use the relative Cayley graph. For a finite symmetric generating
set $X$ write $d_X,d:H\times H\to\Z_{\ge0}$ for the word metrics
with respect to $X$ and to the disjoint union of $X$ with the
alphabets $P\setminus\{1\}$, $P\in\mathcal P$, respectively.
Put $|g|_X=d_X(1,g)$ and $B_X(r)=\{g\mid |g|_X\le r\}$.
A subgroup $U\le H$ is \emph{relatively quasiconvex} with constant
$\kappa_U$ if every vertex of a relative geodesic with endpoints
in $U$ has $d_X$-distance at most $\kappa_U$ from $U$.
A nonidentity element conjugate into a peripheral subgroup
is called \emph{parabolic}, and all other nonidentity elements
are called \emph{loxodromic}. These terms refer to the relative
structure, independently of any action on a tree.

\subsection{The two relative structures}
Let $F$ be free of finite rank with a specified basis and let
$1\ne w\in F$ be cyclically reduced. Write $\ncl w_F$ for its
normal closure in $F$ and suppose $H=F/\ncl w_F$ is torsion-free.
A \emph{Magnus subgroup} of this presentation is generated by a
subset of the basis omitting at least one letter occurring in $w$.
It is freely generated by this subset by the Freiheitssatz
\cite{Mag30}. For a free group with a given basis we allow all
subgroups generated by subsets of the basis.

The \emph{primitivity rank} $\pi(w)$ is the least rank of a
subgroup of $F$ which contains $w$ but does not have $w$ as a
member of a free basis. Put $\pi(w)=\infty$ if there is no such
subgroup. By the torsion theorem \cite[Remark~2.9]{OL}, $w$ is not
a proper power, so $\pi(w)\ne1$. We use the following structure for this presentation.
\begin{enumerate}
\item If $\pi(w)>2$, the group $H$ is hyperbolic. Indeed, for a
nonprimitive $w$, \cite[Theorem~1.3 and Corollary~1.8]{LW} exclude
Baumslag--Solitar subgroups, so \cite[Theorem~A]{Rel} applies with
the empty family. See also \cite[Theorem~7.2]{OL}. For a primitive
relator $H$ is free. In either case the Magnus subgroups are
quasiconvex by \cite[Theorem~4.7]{Lin}. We take $\mathcal P$ empty.
\item If $\pi(w)=2$, let $K$ be the unique maximal subgroup of
rank two containing $w$ as a nonprimitive element. The natural
map $K/\ncl w_K\to H$ is injective
\cite[Theorem~6.17 and Proposition~6.19]{LW}. Denote its image
by $P$, the $w$-subgroup. By \cite[Theorem~4.1]{Rel}, $H$ is
hyperbolic relative to $P$, every Magnus subgroup is relatively
quasiconvex and its intersection with every conjugate of $P$
is cyclic or trivial.
\end{enumerate}
If $P=H$ the Magnus subgroups are therefore cyclic or trivial.
For a free group with no relator we take the empty family.

For the groups \eqref{G} we shall also use a second structure.
A subgroup $D$ of $H$ is \emph{malnormal} if
$D\cap gDg^{-1}=1$ whenever $g\notin D$. A conjugation-invariant
family of nontrivial subgroups is malnormal if its members are
malnormal and distinct members intersect trivially. A family
\emph{carries} a subgroup if one of its members contains it.
Let $\M(H)$ be the least malnormal family carrying all subgroups
isomorphic to
\[
 \BS(m,n)=\gp{b,s\mid sb^ms^{-1}=b^n},\qquad m,n\in\Z^* .
\]
Thus we include $\BS(1,1)\cong\Z^2$. Least means that every
malnormal family carrying all these subgroups carries every
member of $\M(H)$. By \cite[Theorem~A]{Rel}, for every finitely
generated torsion-free one-relator group $H$ the family $\M(H)$
has finitely many conjugacy classes, its members are finitely
generated, and $H$ is hyperbolic relative to representatives of
these classes. This result applies also when $\M(H)$ is empty
or $\M(H)=\{H\}$.

\subsection{Bounds depending on a word}
We return to a fixed relatively hyperbolic group $H$ as at the
beginning of the section. We may assume all peripheral subgroups
proper. If $H$ is peripheral every nonidentity element is parabolic
and the relative calculation is unnecessary.

A peripheral component of a path is a maximal nonempty subpath
labelled in the alphabet of a single $P\in\mathcal P$.
A path has no backtracking if distinct peripheral components
of the same type lie in different left cosets.
We use three facts from \cite[Lemma 2.27, Theorems 1.14, 3.23
and Corollary 3.33]{Os}. First, on a closed path of length $n$
the label of an isolated peripheral component has ordinary length
at most $C_0 n$ for a fixed constant $C_0$. Here components of the same peripheral type are
connected when they lie in the same left coset. Isolation means
that there is no other connected component. This estimate follows
from the linear relative isoperimetric inequality. Second, a vertex
of one side of a relative geodesic quadrilateral is within bounded
\emph{ordinary} distance of a vertex on the other three sides.
Third, a loxodromic element $z$ has positive stable relative
length $\lim_{n\to\infty}d(1,z^n)/n$. This limit exists by
subadditivity and is invariant under conjugation.
We fix the group constants for the present argument. In
Section~\ref{uniform} we compute them for both relative structures
used in the proof.

Fix a finite reduced relative presentation and a constant $C_1$
such that the relative area of every closed path $q$ is at most
$C_1|q|$. Let $M_0$ be the maximum length of a defining relative
relator, taking $M_0=0$ if there are none. For each peripheral
group $P$ let $\Omega_P$ consist of its letters in these relators
and their inverses. By \cite[Lemma~2.27]{Os} the label of an
isolated $P$-component of $q$ is a product of at most
$M_0 C_1 |q|$ letters of $\Omega_P$. Thus for the ordinary length
we may take
\[
 C_0=M_0 C_1\max\bigl(\{1\}\cup
       \{|\omega|_X\mid P\in\mathcal P,\ \omega\in\Omega_P\}\bigr).
\]
For the generating set $X$ chosen in Section~\ref{magdata}
this maximum is $1$.

To test whether an ordinary word of length $l$ represents an
element of $P$, first test for the identity. For a nonidentity
element of $P$ a single $P$-edge closes the path and is isolated,
since the alphabets are disjoint. Test the finite list of words on
$\Omega_P$ of length at most $M_0 C_1(l+1)$ by the word problem.
To compute a relative geodesic for the given word, observe that
its relative length is at most $l$. Closing it by the inverse
ordinary word gives a path of length at most $2l$ on which each
peripheral edge is isolated. Thus the same estimate gives a
finite choice for each letter. Take a shortest representative
among the resulting words.

\begin{lem}\label{track}
For an input $1\ne z\in H$ we can decide whether $z$ is parabolic
and, if so, exhibit a conjugate in a peripheral representative.
Otherwise we can compute a relative quasiconvexity constant for
$\langle z\rangle$ and rational constants $a>0$,
$b\ge0$ such that $d(1,z^n)\ge a|n|-b$ for all $n\in\Z$.
\end{lem}
\begin{proof}
Run the search for a peripheral conjugate in parallel with the
following search. Fix $k$ so large that $k$-local geodesics in
the relative graph are uniform quasi-geodesics without backtracking.
Indeed the local-to-global theorem \cite[III.H.1.13]{BH} allows
fixed quasi-geodesic constants for all sufficiently large $k$.
We may fix rational constants $\lambda\ge1$, $c\ge0$ such that
the length of any subpath is at most $\lambda$ times the distance
between its endpoints plus $c$.
Two vertices in one peripheral coset are at distance at most one,
so the subpath between them has bounded length and for larger
$k$ is itself geodesic.

Look for $m>0$, $h\in H$ and a relative word $u$ of length at
least $k+2$ with $z^m=huh^{-1}$ in $H$ such that every subword
of length at most $k+2$ of the bi-infinite repetition of $u$ is
geodesic. This finite check guarantees the $k$-local condition
even for endpoints in the interiors of edges. For loxodromic $z$ the minimum relative length
in the conjugacy class of $z^m$ tends to infinity, by positive
stable length. A shortest representative has every cyclic
permutation geodesic. Conversely the displayed form gives a linear
lower bound by the quasi-geodesic inequality, writing $n=mj+s$,
$0\le s<m$, and subtracting $2d(1,h)+d(1,z^s)$. More precisely, for $l$ the length of $u$ put
\[
 E=2|h|_X+\max_{0\le s<m}|z^s|_X,\qquad
 a=\frac{l}{m\lambda},\qquad b=\frac{l+c}{\lambda}+E .
\]
Then $d(1,z^n)\ge(l|j|-c)/\lambda-E\ge a|n|-b$, also for
negative $n$. This is impossible for parabolic $z$, whose powers
have bounded relative length.

For the ordinary bound, relative geodesics whose endpoints
differ by at most one ordinary generator have vertex sets at
ordinary Hausdorff distance at most a fixed $K$, by
\cite[Theorem 3.23]{Os}. For endpoints changed by positive total
ordinary distance $r$, insert intermediate geodesics to obtain
$rK$. For unchanged endpoints use $K$.
Compare $[1,z^n]$ with $[h,hu^j]$, where the total change of
endpoints is at most $E$. If the endpoints agree we choose the same geodesic.
The second geodesic has all vertices at uniformly bounded ordinary distance from the
path labelled $u^j$ starting at $h$, by the same theorem with
the fixed quasi-geodesic constants. The comparison applies at every vertex. Indeed no vertex
lies in the interior of a peripheral component since consecutive
peripheral edges of the same type are excluded.
The points $hu^i=z^{mi}h$ are at distance $|h|_X$ from powers of
$z$. The sum of the ordinary lengths of the letters of $u$ bounds
the remaining error. Thus we add this sum and $|h|_X$ to
$(E+1)K$, increasing $K$ to work for both comparisons. This
gives the required bound since left translation by a power of
$z$ reduces any two endpoints in $\gp z$ to $1,z^n$.
\end{proof}

\subsection{The least exponent}
Let $C$ be the ordinary distance bound for vertices of relative
geodesic quadrilaterals from \cite[Corollary~3.33]{Os}. For a
relatively quasiconvex subgroup $U$ put
\[
                         N_U=|B_X(C+\kappa_U)|.
\]
Any upper bound for the size of this ball will suffice.

\begin{prop}\label{period}
Let $u\in H$ be loxodromic. There are at most $N_U$ distinct
left cosets $gU$ such that $u^e gU=gU$ for some $e>0$.
For each of them the least such $e$ is at most $N_U$ and the
double coset $\gp u gU$ meets the ball of radius
$C+\kappa_U+\kappa_{\gp u}$ about $1$ in the ordinary metric.
\end{prop}
\begin{proof}
Take any finite collection of these cosets, say $g_iU$,
$1\le i\le r$, and let $e$ be a positive common multiple of their
positive periods. For a sufficiently large positive integer
$l$, a relative geodesic $[1,u^{el}]$ has a vertex $p$ whose
relative distance from both endpoints exceeds
$C+\max_i d(1,g_i)$. For every $i$ compare this geodesic with
$[g_i,u^{el}g_i]$, joining corresponding endpoints by geodesics
of length $d(1,g_i)$. The vertex $p$ cannot be within ordinary
distance $C$ of a joining side since $d\le d_X$. It is therefore
within ordinary distance $C$ of a vertex of $[g_i,u^{el}g_i]$.
Both endpoints of this side belong to $g_iU$. Hence
\[
                  d_X(p,g_iU)\le C+\kappa_U\qquad(1\le i\le r).
\]
The cosets are disjoint, so $r\le N_U$. This proves the first
assertion. If $e_0$ is the least positive period of $gU$, then
$u^i gU$, $0\le i<e_0$, are distinct cosets with this property.
Thus $e_0\le N_U$.

Finally, $p$ is within ordinary distance $\kappa_{\gp u}$ of a
power $u^j$. Taking a single coset $gU$ in the argument gives
$|u^{-j}gv|_X\le C+\kappa_U+\kappa_{\gp u}$ for some $v\in U$.
\end{proof}

For fixed $U$ with decidable membership the proof gives a finite
list of representatives of all the double cosets in
Proposition~\ref{period}, with repetitions allowed. Enumerate
the indicated ball using Lemma~\ref{track}. For each $g$ in
the ball test
\[
                     g^{-1}u^i g\in U\qquad(1\le i\le N_U).
\]
If all tests fail, discard $g$. Otherwise record the first
successful $i$. This integer generates the subgroup of all
solutions in $\Z$ and is unchanged on $\gp u gU$.

\begin{lem}\label{relative}
Let $H$ be a fixed finitely generated torsion-free group with
solvable word problem, hyperbolic relative to a finite family of
finitely generated subgroups. If one can compute
the rules \eqref{rules} for variable finite lists in each peripheral
subgroup, then one can compute them in $H$.
\end{lem}
\begin{proof}
If $H$ is a peripheral subgroup the assertion is immediate.
Otherwise use Lemma~\ref{track} to conjugate each parabolic
entry into a peripheral representative. Rewrite the result in
its generators by enumeration. By torsion-freeness and
\cite[Theorem~1.4]{Os}, two nontrivial elements in the peripheral
representatives can be conjugate only in the same representative,
and every conjugator between them belongs to it. Thus we use
the given systems separately. No nonzero power of a loxodromic
element is parabolic.

For each ordered pair of loxodromic entries $u,v$, allowing
$u=v$, consider $u^i h=h v^j$. By Proposition~\ref{period}
with $U=\gp v$ it suffices to take $h$ in the ordinary ball of
radius $C+\kappa_{\gp u}+\kappa_{\gp v}$. Indeed multiplication
of $h$ on the left by a power of $u$ or on the right by a power
of $v$ leaves all the solutions $(i,j)$ unchanged.

For fixed $h$ these solutions form a subgroup of $\Z^2$
projecting injectively onto either coordinate. If it is nonzero,
its generator with positive first coordinate satisfies
\[
                 1\le i\le N_{\gp v},\qquad
                 1\le |j|\le N_{\gp u}.
\]
The first assertion follows from the least period of $h\gp v$,
and the second from that of $h^{-1}\gp u$ under $v$. Thus the
word problem and the computable bounds of Lemma~\ref{track}
give a finite test. Retain the rule with coefficients $i,j$
for the least successful positive $i$. All its multiples are
valid and the preceding argument gives completeness.
\end{proof}

\section{Calculations with Magnus subgroups}\label{local}

Let $H$ be a fixed finitely generated torsion-free one-relator group
and let $A,B$ be Magnus subgroups for the same presentation of $H$.
We include the free case. Use the relative structure of
Section~\ref{geo} for this presentation. Thus $A,B$ are relatively
quasiconvex and meet conjugates of peripheral groups at most
cyclically. They are free by the Freiheitssatz. Magnus's algorithm
\cite{Mag32} solves the word problem and decides membership in
$A$ and $B$ \cite{LNB}. A positive
membership test allows rewriting on the given generators by
enumeration.
Write $d_X,d$ for the ordinary and relative metrics in $H$.

For $U,V\in\{A,B\}$ we use Collins's conjugate intersection
theorem \cite[Theorem~2.8]{OL} in the form
\begin{equation}\label{col}
 h\notin UV\quad\Longrightarrow\quad
 U\cap hVh^{-1}\text{ is cyclic or trivial}.
\end{equation}
For $h=u v$ with $u\in U,v\in V$ the intersection is
$u(U\cap V)u^{-1}$. Here $U\cap V$ is inert in $U$
\cite[Lemma~2.10]{OL}, that is, intersecting a finitely
generated subgroup of $U$ with $U\cap V$ cannot increase its
rank. These results apply on the rose of the common presentation,
where the two subgraphs intersect in a connected subgraph. For
subsets of a free basis the assertions also follow directly
from reduced words and the subgroup theorem for free products.

\begin{lem}\label{lox}
Only finitely many double cosets $UhV$ have
$U\cap hVh^{-1}$ containing a loxodromic element. For each
peripheral representative $P$ only finitely many $PgU$ have
$P\cap gUg^{-1}\ne1$.

There are fixed finite lists of nonidentity elements in $U$ and
$V$ with the following property. If $h\notin UV$ and
$1\ne u=h v h^{-1}$ with $u\in U$, $v\in V$, then $u,v$ are
conjugate in their respective groups to powers of entries on
the respective lists. The lists also cover all parabolic
elements of each group in the same way.
\end{lem}

\begin{proof}
For loxodromic $z\in U\cap hVh^{-1}$ compare relative geodesics
$[1,z^n]$ and $[h,z^nh]$, joining corresponding endpoints by
relative geodesics of length $d(1,h)$. Let $C$ be the ordinary
distance bound for vertices of relative geodesic quadrilaterals
\cite[Corollary~3.33]{Os}. For large $n$ the first side has a
vertex at relative distance greater than $d(1,h)+C$ from both
ends. It is at ordinary distance at most $C$ from a vertex of
the second side. Thus some $u\in U$ and $hv\in hV$ are at
ordinary distance at most $C+\kappa_U+\kappa_V$, where
$\kappa_U,\kappa_V$ are relative quasiconvexity bounds. The
ordinary ball of this fixed radius contains $u^{-1}hv$.

The infinite subgroups $U\cap g^{-1}Pg$ fall into finitely
many $U$-conjugacy classes by the induced peripheral structure
\cite[Theorem~9.1]{Hr}. Each nontrivial intersection is infinite
by torsion-freeness. If two such intersections are conjugate
by $u\in U$, say from $g$ to $g'$, then
$g'ug^{-1}\in P$ by peripheral malnormality
\cite[Theorem~1.4]{Os}. Hence $Pg'U=PgU$. For $P=H$ this
assertion is immediate. Take generators of representatives of
these cyclic intersections, for each $P$, to cover the parabolic
elements of $U$, and do the same for $V$.

For each double coset outside $UV$ with a loxodromic element
in the intersection, take a representative $h$. By \eqref{col}
we can choose a generator $c$ of $U\cap hVh^{-1}$.
Add $c$ and $h^{-1}ch$ to the respective
lists. Replacing $h$ by $a h b$, $a\in U,b\in V$, conjugates
these generators by $a$ and $b^{-1}$ in their own groups.
This proves the assertion.
\end{proof}

\subsection{Double cosets and intersections}
Let $U,V\in\{A,B\}$. We first give the local algorithms
assuming that the mixed equation \eqref{mix} can be solved
in $H$. The assumption will be removed in Section~\ref{powers}.

\begin{lem}\label{double}
Suppose one can solve \eqref{mix} in $H$. Given $g,h\in H$
one can decide whether
\begin{equation}\label{ab}
                   u g=h v,\qquad u\in U,\quad v\in V,
\end{equation}
has a solution and find one if it does. Equivalently, one can
decide $h\in UgV$ and exhibit a factorization. For every $h$ one can
compute generators of $U\cap hVh^{-1}$ as words in $U$, with
the corresponding words in $V$ under conjugation by $h^{-1}$.
For variable $x\in H$ one can also compute all $m\in\Z$
with $x^m g\in hV$.
\end{lem}

\begin{proof}
If $H$ itself is peripheral, both groups are cyclic or trivial,
and \eqref{mix} gives all assertions, using $g=h$ for the
intersection. In general we construct a finite automaton for
the first coordinates of solutions of \eqref{ab}.

\smallskip
\noindent\emph{Traversing two paths.}
For a solution take relative geodesics $p$ from $1$ to $u$
and $q$ from $h$ to $hv$. Corresponding endpoints differ by
total ordinary distance at most $l=|g|_X+|h|_X$. By changing
endpoints one ordinary letter at a time and applying
\cite[Theorem~3.23]{Os}, as in Lemma~\ref{track}, assign to
each vertex of $p$ a vertex of $q$ at ordinary distance at most
$D=(l+1)(K+1)$ for a fixed integer $K$. Match the corresponding
ends. If $p$ is constant allow a stationary step to accommodate
both endpoint assignments.

Between consecutive assignments traverse one step of $p$ and
the subpath of $q$ joining the assigned vertices, possibly
backwards. That subpath has relative length at most $2D+1$.
Close the two sides by ordinary paths of length at most $D$
each. The loop has length at most $4D+2$. The ordinary
alphabet is disjoint from the peripheral alphabets and a
geodesic cannot have two peripheral edges of one type in the
same left coset. Thus all peripheral edges are isolated except
possibly a pair, one on each side in a common peripheral coset.
This includes the possibility of adjacent edges of that pair.

By the isolated component estimate \cite[Lemma~2.27]{Os} and
the linear relative isoperimetric inequality, every step apart
from that pair has ordinary length at most
$T=1+C'(4D+2)$ with $C'$ fixed. Traverse the bounded steps
separately, leaving the opposite vertex stationary, and the
exceptional pair simultaneously. Before the pair estimate
distances from the beginning of this traversal, and after it
from the end. At each stage the two vertices are at ordinary
distance at most
\[
                         R=D+(2D+2)T .
\]

\smallskip
\noindent\emph{The automaton.}
Represent the current vertices as $u_i s,h v_i t$ with
$u_i\in U,v_i\in V$. Take all triples $(r,s,t)$ in the following
balls as states, interpreting $r$ as the difference of the vertices,
\[
   r=(u_i s)^{-1}h v_i t,\qquad
   |r|_X\le R,\qquad |s|_X\le\kappa_U,\quad |t|_X\le\kappa_V .
\]
The bounds on the offsets $s,t$ follow from relative
quasiconvexity. The initial and final states are $(h,1,1)$
and $(g,1,1)$. From $(r,s,t)$ to $(r',s',t')$ the step labels
$a,b$ on the two paths must satisfy
\[
     ar'=rb,\qquad s a(s')^{-1}\in U,\qquad t b(t')^{-1}\in V .
\]
Output $s a(s')^{-1}$. For steps of ordinary length at most
$T$, including stationary steps, use direct enumeration and
membership tests.

For a paired step take $a,b,r,r'\in P$ for the same peripheral
representative $P$. Indeed all four endpoints of a pair lie in
one left coset of $P$. For fixed offsets the possibilities for $a$
before imposing the first equation are
\[
 P\cap s^{-1}Us'=(P\cap s^{-1}Us)a_0
\]
if nonempty, with $a_0$ any witness. The possibilities for $b$
are given by the analogous formula in $V$. Emptiness, witnesses
and generators of the two cyclic or trivial subgroups are
finite data fixed in advance, since the offsets range over
\emph{fixed} balls. The elements $r,r'$ vary with the input,
and we test their membership in $P$ as in Section~\ref{geo}.
Writing $a=c^i a_0$, $b=d_0^j b_0$, with trivial generators
allowed, leaves just
\[
                    c^i a_0 r'b_0^{-1}=r d_0^j .
\]
Apply \eqref{mix}. A nonempty projection onto $i$ is of the
form $i_0+e\Z$, possibly $e=0$. The outputs are then
\[
        \gp{s c^e s^{-1}}\ s c^{i_0}a_0(s')^{-1}.
\]
Both the generator and the representative can be rewritten in
$U$. For each such transition use a separate intermediate state.
Enter it by an empty step, allow a loop there for each sign of
the generator and exit by the representative. For $e=0$ the
representative alone suffices. No other transition uses this
intermediate state.

For each transition between triples on an accepting path,
including any complete traversal through an intermediate state,
choose a pair $a,b$ giving its output. The products of $a$
and $b$ along the path
are respectively the output $u$ and the product $v$ of the
second coordinates $t b(t')^{-1}$, because offsets cancel.
Multiplying the equations $ar'=rb$ along the path gives
$ug=hv$. The traversal above gives an accepting path for
every solution, even if some
subpaths were traversed backwards. Finite graph search decides
emptiness and produces a witness, with $v=h^{-1}ug$.

\smallskip
\noindent\emph{Computing the intersection.}
Run the construction with $g=h$. The accepted outputs are
precisely $I=U\cap hVh^{-1}$. Delete states and edges on no
accepting path. For each remaining state $i$ choose a path
from the initial state to $i$ with label $w_i$, choosing the
empty path at the initial state. For each edge from $i$ to $j$
with label $a$ take $w_i a w_j^{-1}$. This element is in $I$,
since the paths with labels $w_i a,w_j$ have a common accepting
continuation. Together with the $w_i$ at accepting states these
elements generate $I$ by telescoping along every accepting
path. Conjugate each generator by $h^{-1}$ and rewrite in $V$.
Thus if $(u_0,v_0)$ solves \eqref{ab}, all solutions are
\[
        (c u_0,h^{-1}ch\,v_0),\qquad c\in I .
\]

\smallskip
\noindent\emph{A variable cyclic subgroup.}
For $x=1$ test whether $h^{-1}g\in V$. Otherwise replace the first
group by $\gp x$ and output the exponent $i$ of each first
coordinate $s a(s')^{-1}=x^i$. For loxodromic $x$ compute the
offset bound $\kappa$ and constants $a_x>0,b_x\ge0$ of
Lemma~\ref{track}. The second offset bound stays fixed. For
a paired step we have
\[
              a_x|i|-b_x\le d(1,x^i)\le 2\kappa+1 .
\]
Enumerate the possible $i$, set $a=s^{-1}x^i s'$ and
$b=r^{-1}ar'$, and test the peripheral and second offset
conditions. For bounded steps the same argument uses
$2\kappa+T$. Hence no table depending on the variable offsets
is required.

For parabolic $x$ find $x=k x_0 k^{-1}$ with $x_0\in P$ and
replace $x,g,h$ by $x_0,k^{-1}g,k^{-1}h$. For the first geodesic
from $1$ to $x_0^i$ take a single $P$-edge if $x_0^i\ne1$ and
the constant path if $x_0^i=1$. In both cases the offsets are $1$.
Allow steps $x_0^i$, including stationary steps. For a bounded label $a$, solve
$x_0^i=a$ by \eqref{mix}. For a paired step in $P$ use the
same equation for the labels as before with $c=x_0,a_0=1$.
The exponent outputs are again singletons or progressions,
realized by paths and loops. The state equations still prove
soundness, even when several such steps are used.

In either case a successful path gives one exponent. The set
of all such exponents is a coset of
$\{i\in\Z\mid x^i h\in hV\}$ in the corresponding coordinates.
Use $g=h$ and the preceding generator calculation in the
additive group $\Z$ to compute that subgroup.
\end{proof}

\section{Equations in two powers}\label{powers}

Consider a finite connected graph of groups with torsion-free
vertex groups. Suppose normal forms are effective, including
membership and rewriting in the incident edge groups. Suppose
also that we have vertex algorithms for \eqref{mix}. At each vertex group
$H$ and incident edge image $E\le H$ suppose we can compute
\begin{equation}\label{hit}
 \{i\in\Z\mid x^i fE=gE\},\qquad x,f,g\in H .
\end{equation}
This is empty or a coset of a subgroup of $\Z$, possibly a singleton.

\begin{lem}\label{mixedtree}
Under the above hypotheses the mixed equation is solvable in
the fundamental group $G$ in either of the following cases.
\begin{enumerate}
\item[\rm(i)] The edge groups are free of finite rank with given
bases. The ranks of the pointwise stabilizers of finite segments
containing at least one edge are bounded.
\item[\rm(ii)] Every segment of three edges has trivial pointwise
stabilizer.
\end{enumerate}
\end{lem}
\begin{proof}
Put $y'=gyg^{-1}$ and $z=hg^{-1}$. Then \eqref{mix} is equivalent to
$x^m(y')^{-n}=z$. The set of pairs is unchanged. In particular,
given one solution $(m_0,n_0)$ we have $z=x^{m_0}(y')^{-n_0}$,
so $x^i=z(y')^j z^{-1}$ is equivalent to $x^i=(y')^j$.
Writing $y$ for $y'$ for the rest of the proof, we solve
\begin{equation}\label{xy}
                          x^m y^{-n}=z .
\end{equation}
Denote by $T$ the Bass--Serre tree and by
$d_T$ its path metric, with edges of length one. Use cyclic reduction to obtain a fixed
vertex for an elliptic element or a fundamental interval of
the axis of a translation \cite{Serre}. We give the three
cases for this tree action.

\smallskip
\noindent\emph{Both elements are elliptic.}
Choose vertices $v,w$ fixed by $x,y$, respectively.
Necessarily $x^m w=zw$. Compare the paths from $v$ to $w$ and
from $v$ to $zw$. Different lengths give no solution. Starting
with all $m\in\Z$, impose equality on successive edges. If the
current set is $m_0+d\Z$, then $x^d$ fixes the current vertex
and $x^{m_0}$ takes it to the specified one. Pull the required
next edge back by $x^{-m_0}$. In vertex coordinates the test
for $m=m_0+di$ is
\[
                          (x^d)^i aU=bU
\]
where $U$ is the relevant edge image, after checking that the edge types agree.
Here $aU,bU$ represent the two edges and $x^d$ denotes its vertex coordinate. This is the
calculation in \eqref{hit}. Singletons can be tested
directly. At the end, for the resulting progression, solve
\[
                 (x^d)^i y^{-n}=x^{-m_0}z
\]
in the stabilizer of $w$ by the vertex algorithm. Indeed $x^d$ and
$x^{-m_0}z$ both fix $w$, also when $d=0$. Apply the map $\Z^2\to\Z^2$, $(i,n)\mapsto(m_0+di,n)$,
to a solution and its linear part to the generators of differences. Integer row operations give a basis
of the resulting subgroup of $\Z^2$. In particular we can
test membership in a cyclic subgroup generated by an elliptic
element by taking the other element to be $1$.

\smallskip
\noindent\emph{One element is a translation.}
Suppose $x$ translates and $y$ fixes $w$. The displacement from
$w$ to $zw$ bounds $|m|$ times the translation length of $x$.
Test these finitely many choices using the preceding cyclic
membership calculation. There is at most one such $m$, since
no nonzero power of $x$ fixes $w$. For this $m$ the exponent $n$
is unique if $y\ne1$, and arbitrary if $y=1$ and $x^m=z$.
Invert \eqref{xy} for the other case.

\smallskip
\noindent\emph{Both elements are translations.}
Use edge midpoints $f,h$ on the axes of $x,y$ respectively,
and write $l_x,l_y$ for their translation lengths. At a solution
$d_T(x^{-m}f,y^{-n}h)=d_T(f,zh)$, so
\[
       \big||m|l_x-|n|l_y\big|\le d_T(f,h)+d_T(f,zh).
\]
Fix the signs, allowing zero in either half-line when needed.
The difference $|m|l_x-|n|l_y$ has finitely many possible
integer values. For each, the nonnegative solutions for
$(|m|,|n|)$ are empty or form an arithmetic ray, since the
primitive positive increment is
$(l_y,l_x)/\gcd(l_x,l_y)$. Thus each ray has the form
$(m,n)=(m_0+a j,n_0+b j)$ for $j\ge0$, with $a,b\ne0$ and
$|a|l_x=|b|l_y$. A required nonzero coordinate is enforced by advancing the
initial pair if necessary. Put $p=x^a$, $q=y^b$,
$L=|a|l_x$ and $w=x^{-m_0}z y^{n_0}$. We must decide
\begin{equation}\label{ray}
                          p^j q^{-j}=w,\qquad j\ge0 .
\end{equation}

Choose positive integers $s,M$ with $sL>d_T(f,h)+3$ and
$(M-s)L>d_T(f,wh)+3$. Put $e=p^{-s}f$, using the same symbol
for the edge. If $j\ge M$ is a solution, the paths
$[f,p^{-j}f]$ and $[h,q^{-j}h]$ have a common oriented subsegment
obtained by deleting from the first path an initial length $d_T(f,h)$
and a final length $d_T(f,wh)$. Indeed
$d_T(p^{-j}f,q^{-j}h)=d_T(f,wh)$, so each point strictly
between these cuts separates $f,h$ from $p^{-j}f,q^{-j}h$.
For $0\le i\le j-M$ both $e$ and $p^{-i}e$ are strictly
between the cuts, as are the adjacent edges. Travelling distance $iL$ from $e$ in the
common direction therefore gives $p^{-i}e=q^{-i}e$.
Thus, with $F=\Stab_G(e)$ and $u_i=p^i q^{-i}$,
\begin{equation}\label{race}
             u_i\in F\quad(0\le i\le j-M),\qquad
             u_{j-M}=p^{-M}wq^M .
\end{equation}
Conversely the last equality alone suffices.

The same argument on the two edges adjacent to $e$ on the
axis shows that $u_i$ fixes all three edges for $0\le i\le j-M$.
Thus in case (ii) a solution with $j>M$ implies $u_1=1$,
so $p=q$ and $u_i=1$ for all $i$. It suffices in this case
to test $0\le j\le M$. We proceed under assumption (i).

Test $j<M$ directly. For the rest run two searches in parallel.
Compute successive $u_i$ until one fails membership in $F$.
For a failure at $i$ only $M\le j<M+i$ need
still be tested by \eqref{race}. In the
second search enumerate finitely generated subgroups $V\le F$
until
\[
                      u_1\in V,\qquad pVp^{-1}\le V .
\]
To test membership in $F$ check whether the element fixes $e$.
On success rewrite in the given basis by enumeration. Thus we can
test both conditions using a finite generating set of $V$ and
Stallings folding \cite{KM}. If the first search never stops, then
$p^i u_1p^{-i}=u_{i+1}u_i^{-1}\in F$ for every $i\ge0$.
Consequently
\[
                       V_0=\bigcap_{i\ge0}p^{-i}Fp^i
\]
contains $u_1$ and satisfies $pV_0p^{-1}=V_0\cap pFp^{-1}\le V_0$.
It is finitely generated. Indeed the edges $p^{-i}e$ lie on
the axis of $p$, so the finite initial intersections are
pointwise stabilizers of the segments spanned by these edges.
They have bounded ranks by (i). To see that
their intersection has the same rank bound, use the Schreier
graphs in $F$. Each finite subgraph for the intersection embeds
under the maps on coset graphs induced by inclusion
$V_0\le\bigcap_{i=0}^n p^{-i}Fp^i$ for all sufficiently large $n$, since
finitely many distinct cosets eventually remain distinct. A
violation of the rank bound is witnessed on a finite subgraph.

Once $V$ is found, all $u_i$ lie in $V$ by
$u_{i+1}=pu_ip^{-1}u_1$. Test the target $p^{-M}wq^M$ for
membership in $V$. If it lies outside $V$ no solution with $j\ge M$ exists.
Otherwise compute a free basis of $V$ and rewrite the target
and the conjugates by $p$ of the basis elements. For a new
free generator $d$, define
\[
 \psi\colon V*\langle d\rangle\longrightarrow V*\langle d\rangle,
 \qquad \psi(v)=pvp^{-1}\ (v\in V),\qquad \psi(d)=u_1d .
\]
Then $\psi^i(d)=u_i d$. The orbit algorithm of
Carvalho and Delgado \cite{CD} for endomorphisms
of finitely generated free groups decides whether
$(p^{-M}wq^M)d$ is one of these iterates, including $i=0$.
This is precisely the test in \eqref{race} with $j=i+M$.
Alternatively, $\psi$ is injective, since conjugation by $p$ is
injective on $V$ and $d\mapsto u_1d$ extends to an automorphism
fixing $V$. Thus \cite[Lemma~4.1]{Logan} applies to conjugacy of
the iterates of $d$ with the target. Two words $v d,v'd$ with
$v,v'\in V$ are conjugate only if $v=v'$, by cyclic reduction.
Thus a terminating search decides the remaining question,
and at least one of the two searches terminates.

A positive decision gives a witness by enumeration. To compute
the subgroup of differences solve $x^i=y^j$ with nonzero
exponents by the same test (in the normalized coordinates).
If nontrivial it is cyclic, since projection onto $i$ is
injective, and $|i|l_x=|j|l_y$. Enumerate increasing positive
$i$ and the two possible signs of $j$ to find a generator.
This proves the lemma.
\end{proof}

\subsection{Application to one-relator groups}

\begin{prop}\label{mixedol}
In every fixed finitely generated torsion-free one-relator group
one can solve \eqref{mix}. Consequently the algorithms of
Lemma~\ref{double} apply to each fixed pair of Magnus subgroups
in a common presentation of any such group.
\end{prop}

\begin{proof}
Choose a finite hierarchy by \cite[Theorem~4.13 and
Remark~4.14]{OL}, stopping at a free group. Every base embeds
and is torsion-free, so even the terminal finite cyclic group
of the hierarchy theorem is trivial. Each step has
the form
\[
 G=\gp{H,t\mid t^{-1}a t=\sigma(a)\ (a\in A)},
 \qquad \sigma\colon A\longrightarrow B
\]
with $\sigma$ an isomorphism between two Magnus subgroups
for one presentation of $H$. We can use this presentation
when working in $H$, even if a different one is used to
split $H$ at the next level. The changes of generators are
fixed finite data.

Let $T$ be the Bass--Serre tree at a step. We first bound the
ranks of pointwise stabilizers of finite segments containing
an edge. At a common vertex, in coordinates putting the last
edge of a segment in standard position, its stabilizer is
$U$ and the next edge has stabilizer $hVh^{-1}$, with
$U,V\in\{A,B\}$. If $S\le U$ is the pointwise stabilizer of the segment,
the new stabilizer is $S\cap (U\cap hVh^{-1})$. For
$h\notin UV$ it has rank at most one by \eqref{col}. For
$h\in UV$ the inertness stated after \eqref{col} gives rank
at most $\rk S$. Starting at one edge gives the uniform bound
$\max\{1,\rk A\}$. The argument concerns ranks only and
requires no algorithm for finding intersections.

At a free level use Stallings folding \cite{KM}. Indeed
$x^m g=h y^n$ is equivalent to
$x^m=hg^{-1}(g y g^{-1})^n$. Intersect the cyclic subgroup
$\gp x$ with the indicated left coset of $\gp{g y g^{-1}}$.
For the coset, attach a path labelled $hg^{-1}$ leading to
the base point of the cyclic subgroup graph and fold, keeping
its initial point and the old base point marked. Reduced paths
between the marks read precisely the reduced words in the
coset. In the product with the graph of $\gp x$ look for
a path between the marks in the first coordinate and from
the base point to itself in the second. A common element
gives a witness by rewriting. For the homogeneous equation
intersect the two cyclic subgroups
and rewrite a generator in each. A trivial base gives a free
exponent coordinate, with the remaining equation just cyclic
membership or the word problem.

Suppose now that the mixed equation can be solved in the
base group $H$. By Lemma~\ref{double} we can compute \eqref{hit}
at both incidences. The edge groups are free on the given Magnus
generators, and we have just proved the rank bound. Thus
Lemma~\ref{mixedtree}(i) gives the mixed equation in $G$.
Induction along the hierarchy proves the proposition.
\end{proof}

\section{Reduction to the intersection of the associated subgroups}\label{reduction}

Let $H$ be a finitely generated torsion-free one-relator group,
possibly free. Let $A,B$ be Magnus subgroups in the same
presentation, as in Section~\ref{local}. Let $\sigma:A\to B$ be an isomorphism. Put
\begin{equation}\label{splitting}
 G=\gp{H,t\mid t^{-1}at=\sigma(a)\ (a\in A)},\qquad J=A\cap B .
\end{equation}
Write $\iota_0,\iota_1:A\to H$ for the inclusion and the
composition of $\sigma$ with the inclusion of $B$, respectively.
The edge $gA$ of the Bass--Serre tree goes from $gH$ to $gtH$.
The group $G$ is torsion-free since every element of finite
order fixes a vertex.

Let $\sigma^{-1}:B\to A$ be the inverse isomorphism. Define
\begin{equation}\label{aux}
 M=\gp{A,t\mid t^{-1}\sigma^{-1}(j)t=j\ (j\in J)} .
\end{equation}
Both $\sigma^{-1}(J)$ and $J$ are subgroups of the free group
$A$. The homomorphism $\rho:M\to G$ is the inclusion on $A$
and sends $t$ to $t$. The defining relations hold in $G$ since
$\sigma(\sigma^{-1}(j))=j$. By the normal form theorem $A$
embeds in $M$ and in $G$. We shall use no further injectivity
of $\rho$. Lemma~\ref{double} and Proposition~\ref{mixedol}
give generators of $J$ in both sets of coordinates. It suffices
to impose the relations in \eqref{aux} on these generators,
since both sides define homomorphisms from $J$ to $M$.

\begin{prop}\label{step}
If one can compute a finite
description of conjugacy of powers of a variable finite list
in each of $H,M$, then one can do the same in $G$.
\end{prop}

In the proof use the relative structure of Section~\ref{geo}
associated with the given presentation of $H$. The local
calculations are available by Proposition~\ref{mixedol}.
In particular we can decide membership in $UV$ for
$U,V\in\{A,B\}$, find a factorization and solve \eqref{ab}
in either pair of incidence coordinates.

\subsection{Passage through a vertex}
In this section ellipticity refers to the tree of \eqref{splitting}.
If $w\in G$ fixes an edge $gA$, its \emph{coordinate} at this edge
is $g^{-1}wg\in A$, determined up to conjugacy in $A$. At the two
ends, with representatives $g$ and $gt$, the coordinates in $H$
are its images under $\iota_0$ and $\iota_1$, respectively.

A pair of successive edges of a geodesic determines a passage
through their common vertex. In vertex coordinates put the first
incidence in standard position. The incidence groups are then
$U$ and $hVh^{-1}$, with $U,V\in\{A,B\}$ and $h\in H$.
We call the passage \emph{standard} if one edge enters and the
other leaves and $h\in UV$. This condition is independent of
the representatives since the double coset $UhV$ is unchanged.
For two distinct edges of the same incidence type we have
$U=V$ and $h\notin U$. Consequently at every nonstandard passage
the stabilizer of the two edges is cyclic or trivial by \eqref{col}.

\begin{lem}\label{chain}
There is a fixed finite list $S$ of nonidentity elements of $A$
with the following properties. Suppose a nonidentity element
fixes a pair of successive edges. Write $a,b\in A$ for its coordinates on the two
edges, each determined up to conjugacy in $A$.
\begin{enumerate}
\item At a standard passage $a\sim_M b$.
\item At any nonstandard passage $a,b$ are conjugate in $A$ to powers
of members of $S$.
\end{enumerate}
We may arrange also that every parabolic element of either
incidence subgroup has this second property in its edge coordinates.
\end{lem}
\begin{proof}
At a standard passage reverse the order of the edges if necessary
and write $\sigma(a)=h b h^{-1}$, where $h=b_1a_1$ with
$b_1\in B$, $a_1\in A$. Then
\[
 j=b_1^{-1}\sigma(a)b_1=a_1 b a_1^{-1}\in J.
\]
Consequently $a$ is conjugate in $A$ to $\sigma^{-1}(j)$
and $b$ to $j$. The relation in \eqref{aux} applies.

For the second assertion take the two lists in
Lemma~\ref{lox} for each ordered pair of incidences. Bring
each list back to $A$ by the inverse of the corresponding
incidence isomorphism onto its image. Their union has the
required property, including the assertion on parabolic elements.
\end{proof}

\subsection{The conjugacy calculation}
\begin{proof}[Proof of Proposition~\ref{step}]
\emph{Elliptic elements.} Cyclically reduce the input words. Separate the elliptic
elements from the translations and conjugate each elliptic
element into $H$. Since $G$ is torsion-free, a nonzero power
of any input element is nontrivial.

Write $u_1,\ldots,u_k$ for the resulting elements of $H$.
We first enlarge the fixed list $S$ of Lemma~\ref{chain} by
a finite list depending on the input. For each loxodromic
$u=u_i$ and each $U=\iota_j(A)$, $j=0,1$, find representatives
of all double cosets $\gp u hU$ with $\gp u\cap hUh^{-1}\ne1$.
Use Proposition~\ref{period} and the algorithm
following it. For each representative $h$ obtained, let $d$
be the least positive exponent with $h^{-1}u^d h\in U$ and
adjoin
\[
                        \iota_j^{-1}(h^{-1}u^dh)
\]
to the list. Here $\iota_j^{-1}:U\to A$ is the inverse in
incidence coordinates, computed by Magnus membership and rewriting.
Write $S_1$ for the resulting list. Suppose $u^m$, $m\ne0$,
fixes the incident edge represented by $h'U$, where $h'=u^l h v$,
$v\in U$. Then
\[
 (h')^{-1}u^m h'=v^{-1}h^{-1}u^m h v\in U .
\]
Thus $d$ divides $m$ and the edge coordinate is conjugate in $A$
to the $(m/d)$-th power of the element just adjoined. For
parabolic $u$ the corresponding assertion follows from
Lemma~\ref{chain}, since the nonzero power is again parabolic.

Take a finite description of conjugacy of powers in $H$ for
the list consisting of the $u_i$ together with both incidence
images of $S_1$. Take another such description in $M$ for $S_1$.
For every $a\in S_1$ join its index in the second list to
the two indices of its images in the first by rules with
coefficients $(1,1)$.

Cutting a path of rules at the joining rules, as in Section~\ref{prelim},
shows that every connection between original entries gives a
conjugacy in $G$ by $\rho$ and the relations of \eqref{splitting}. Conversely suppose
$u_i^m=gu_j^ng^{-1}$ with $mn\ne0$. The element $u_i^m$ fixes
both endpoints and hence every edge of the path from $H$ to
$gH$. We make no assumption that $u_i$ fixes this path. Length
zero is covered by the rules in $H$. Otherwise mark the first
and last edges and both edges of each nonstandard passage.
The calculation above applies to the first edge at $H$. Translating
the last edge by $g^{-1}$ gives the same calculation at $H$
for $u_j^n$. For the other marked edges use Lemma~\ref{chain}.
At each marked edge we can therefore choose a representative so
that the coordinate is a power of an entry of $S_1$.

At the endpoints and across a nonstandard passage, the two
elements in vertex coordinates are conjugate in $H$. Between
successive marked edges separated only by standard passages
the two coordinates are conjugate in $M$ by repeated application
of Lemma~\ref{chain}. A change of edge representative conjugates
the coordinate in $A$, which changes neither assertion. If there
is just one edge, its single coordinate joins its two incidence
images. Hence the rules
give precisely the required description for elliptic entries.

\smallskip
\noindent\emph{Translations.}
A translation cannot be conjugate to an elliptic element.
For now consider ordinary conjugacy of two translations
$x,y$. Reject unequal translation lengths. Each
axis is periodic, and the presence of any nonstandard passage
is decidable on one period, including its end passage.
If only one axis contains such a passage there is no conjugacy.

Suppose the axis of $x$ contains a nonstandard passage. Take an
edge $f$ of that axis and a finite segment $I$ containing
$f,x^{-1}f$ and this passage. Its pointwise stabilizer $K_I$ is
cyclic or trivial.

A conjugator $s$ with $sx=ys$ takes the axis of $x$ to that of $y$.
There are finitely many choices for the image of $f$ up to
translation by $y$. Each fixes the required matching of $I$,
by the direction of translation. Reject a mismatch of edge
orientations. We describe how to find all elements which take
the edges of $I$ to the prescribed edges, in the given order.

Start with two successive edges of a nonstandard passage in $I$.
Using the vertex representatives at their common vertex and its
prescribed image, write the source pair as $U,hV$ and the target
pair as $U,h'V$. Here $U,V$ are the respective incidence groups
and we have chosen the vertex representatives so that the first
edge in each pair is represented by $U$.
An element taking the source vertex to the target vertex is
represented in these coordinates by $u\in H$. It matches the
two pairs precisely when
\[
                     u\in U,\qquad uh=h'v\quad(v\in V).
\]
Lemma~\ref{double} finds a solution $u_0$ or decides that there
is none. The full set of first coordinates is
$u_0(U\cap hVh^{-1})$, since $u_0^{-1}u$ fixes the source pair
if and only if $u$ realizes the same match. This intersection is trivial or cyclic
by \eqref{col}, and its generators are computable by the same
lemma. In the cyclic case compute a free basis of this subgroup
in $U$ by folding \cite{KM}. We require a generator of the
subgroup itself. Returning to $G$ gives all the required
elements for this pair in the form $s_0\gp c$, allowing $c=1$.
Here $c$ generates the pointwise stabilizer of the source pair.

Extend the matched segment at either end. If $c=1$, check the
new edge directly. Otherwise pull its prescribed image back by
$s_0^{-1}$. The two edges to be compared are now incident to
the same vertex, which $c$ fixes. Check that their types agree.
Write the edges as $aV,bV$ in vertex coordinates and let $c_0\in H$
be the coordinate of $c$ there. The admissible exponents are
\[
                \{i\in\Z\mid c_0^i aV=bV\}.
\]
The last assertion of Lemma~\ref{double} computes this set.
If it is empty this matching fails. If it is $i_0+d\Z$, replace
$s_0$ by $s_0c^{i_0}$ and $c$ by $c^d$, also when $d=0$. This
gives exactly the elements matching the longer segment, since
the new constraint was imposed on the whole preceding coset.
Continuing in both directions gives $s_0 K_I$ with $K_I=\gp c$.

For trivial $K_I$ test $s_0$ directly. Otherwise solve
\[
         c^j(xcx^{-1})^{-j}=s_0^{-1}ys_0x^{-1}.
\]
Both bases belong to the free edge group at $f$ since
$c$ fixes $f$ and $x^{-1}f$. Test the right side for membership
in $\Stab_G(f)$ by the action on the tree. Rewrite in its free
basis and solve the mixed equation with independent exponents
as in Proposition~\ref{mixedol}. Intersect the resulting coset
in $\Z^2$ with the diagonal by integer row operations. This
decides if $s_0c^j$ is a conjugator.

Suppose now that all passages are standard. The two axes are directed,
that is, each admits a traversal following the edge orientations.
Define the height homomorphism $\chi:G\to\Z$ by $\chi(H)=0$
and $\chi(t)=1$. Then $\chi\circ\rho:M\to\Z$ gives the height
in $M$. On a directed axis $\chi$ gives signed translation
length. Check that the signs for $x$ and $y$ agree. After inverting both if necessary,
cyclic reduction gives words with only positive stable letters.
Every coefficient between two such letters, including the
cyclic junction, lies in $BA$. Write the $i$-th coefficient as
$b'_i a'_i$, with $b'_i\in B$ and $a'_i\in A$. Use
$tb'_i=\sigma^{-1}(b'_i)t$ and cyclically permute. The new
coefficients $a'_i\sigma^{-1}(b'_{i+1})$ belong to $A$, with
indices taken cyclically. This gives
\[
                x=t a_1\cdots t a_r,\qquad
                y=t b_1\cdots t b_r,\qquad a_i,b_i\in A .
\]
Regard $x,y$ also as elements of $M$. We claim that for directed
words of the displayed form with coefficients in $A$ we have
\[
                  \rho(x)\sim_G\rho(y)
                   \quad\Longleftrightarrow\quad x\sim_M y .
\]
The form of the words is essential. In the first example of
Section~7.2 we exhibit $w\in\ker\rho$ such that $t$ and $tw$ have
height one and the same image in $G$. Their images in the
abelianization of $M$ are distinct, so they are not conjugate in $M$.

One implication follows by applying $\rho$. To prove the other
we first work in $G$, omitting $\rho$ on words. Put
$p_i=(ta_1)\cdots(ta_i)$, $q_i=(tb_1)\cdots(tb_i)$ for
$0\le i\le r$, with $p_0=q_0=1$. The edges $p_i A$, $0\le i<r$,
form a fundamental segment on the axis of $x$, since consecutive
edges are directed and $p_r=x$. The same holds for $y$.

Suppose $sx=ys$. Then $sA=y^k q_i A$ for some $k\in\Z$ and
$0\le i<r$. Consequently $c=q_i^{-1}y^{-k}s\in A$ conjugates
$x$ to $q_i^{-1}yq_i$. The latter word is a cyclic permutation
of the factors of $y$ and is conjugate to $y$ also in $M$.
Use this permutation as the new $y$ and renumber its factors
and prefixes. Now $cx=yc$ and $cA=A$. As $c$ preserves the
direction of translation between the two axes, it sends the
$i$-th edge $p_i A$ to $q_i A$, including $i=r$. Hence
\[
 c_i=q_i^{-1}cp_i\in A\quad(0\le i\le r),\qquad c_0=c_r=c.
\]
Computing $c_i$ from $c_{i-1}$ in $G$ gives
\[
 c_i=b_i^{-1}\sigma(c_{i-1})a_i,\qquad
 j_i=\sigma(c_{i-1})=b_i c_i a_i^{-1}\in B\cap A=J.
\]
The equality $j_i=b_i c_i a_i^{-1}$ holds in the free group $A$.
Since $c_{i-1}=\sigma^{-1}(j_i)$, the defining relation of
$M$ for $j_i$ gives
\[
                       c_{i-1}t a_i=t b_i c_i\quad\text{in }M .
\]
Successive substitution gives $cx=yc$ in $M$, as required.
The only equalities carried back from $G$ were equalities
between elements of $A$.

\smallskip
\noindent\emph{Powers of translations.}
A translation and all its nonzero powers have the same axis. Use separate
lists according as this axis has a nonstandard passage or has
only standard passages. No rule between the two lists is needed,
nor can a translation have a nontrivial power conjugate to
a power of an elliptic element.

Denote the original translation entries by $u_i$, keeping
their original indices. For $u_i$ in the second list choose $\epsilon_i=\pm1$
so that $u_i^{\epsilon_i}$ has positive height. Construct a word
$w_i$ in $M$ as above with $u_i^{\epsilon_i}\sim_G\rho(w_i)$.
All $w_i$ have positive height. For $m,n>0$ the preceding proof
applied to the repeated words gives
\[
       \rho(w_i)^m\sim_G\rho(w_j)^n
               \quad\Longleftrightarrow\quad w_i^m\sim_M w_j^n.
\]
Indeed if $m\,\chi(\rho(w_i))\ne n\,\chi(\rho(w_j))$, both
sides are false. Otherwise the repeated words have the same
number of factors and the prefix calculation applies.
Simultaneous inversion covers $m,n<0$, and opposite signs are
impossible by height. Use a separate copy of the system in $M$ with index
$i'$ for $w_i$ and add the rules
\[
                 (i,z)\longleftrightarrow(i',\epsilon_i z).
\]
Keeping $i'$ distinct from $i$ is essential when $\epsilon_i=-1$.

For each pair $u_i,u_j$ from the first list, including $i=j$,
take both choices of each sign $\epsilon,\delta$ and put
$x=u_i^\epsilon$, $y=u_j^\delta$. Let $\|\,\cdot\,\|$ denote
translation length. Choose relatively prime positive integers
$a,b$ with $a\|x\|=b\|y\|$. All pairs of positive exponents
giving equal translation lengths are then $(ad,bd)$ with $d>0$.
For $k=1,2$ test $x^{ka}\sim_G y^{kb}$ by the finite segment
calculation above. On success include the rule
\[
               (i,\epsilon ka z)\longleftrightarrow(j,\delta kb z).
\]

Indeed if $X=x^a$ and $Y=g y^b g^{-1}$ satisfy $X^d=Y^d$
for $d>0$, they translate the same axis by the same amount
in the same direction. The pointwise stabilizer of this
axis is cyclic or trivial by its nonstandard passage. It contains
$YX^{-1}$ and is normalized by $X$, so $X^2$ commutes with
$YX^{-1}$ and therefore with $Y$. Consequently $X^2=Y^2$ by
torsion-freeness and $(X^2)^d=(Y^2)^d$. For odd $d$,
\[
       X=X^d(X^2)^{-(d-1)/2}=Y^d(Y^2)^{-(d-1)/2}=Y .
\]
Thus the first test suffices for every odd multiplier and the
second for every even multiplier. This proves completeness.
\end{proof}

\section{A two-generator presentation}\label{two}

\subsection{The presentation of the auxiliary group}
Suppose that the base $H$ in \eqref{splitting} has a one-relator
presentation on $x_0,\ldots,x_d$ whose cyclically reduced relator
involves both $x_0$ and $x_d$, where $d\ge1$. Take
\[
 A=\gp{x_0,\ldots,x_{d-1}},\qquad B=\gp{x_1,\ldots,x_d},
 \qquad \sigma:A\to B,\quad x_i\mapsto x_{i+1}.
\]
These are free bases by the Freiheitssatz. Put
$C=\gp{x_1,\ldots,x_{d-1}}$, with $C=1$ for $d=1$.
The Magnus subgraphs in the rose of this presentation meet in
the subrose for $C$, a single vertex if $d=1$. Thus their
intersection is connected. Collins's intersection theorem
\cite[Theorem~2.7]{OL} gives
\[
                    J=A\cap B=C\quad\text{or}\quad J=C*\gp u ,
\]
where $\gp u$ in the second case is infinite cyclic.

One can distinguish the alternatives and find $u$. Compute
generators of $J$ in both bases by Lemma~\ref{double} and
Proposition~\ref{mixedol}. Test whether they belong to $C$ in
$A$. If some generator lies outside $C$, enumerate words $u$ in
these generators until $\gp{C,u}=J$, testing equality by folding
in $A$. Existence follows from the intersection theorem. Since
$J$ has rank $d$, the resulting $d$ generators form a basis
by Hopficity. The same word in the generators of $J$ gives both
expressions for $u$.

In \eqref{aux} the relations for the basis of $C$ are
\[
                 t^{-1}x_{i-1}t=x_i\qquad(1\le i<d).
\]
If $J=C$, these are all the relations, and elimination gives
the free group on $x_0,t$. In the exceptional case write
\[
             u=U(x_1,\ldots,x_d)=V(x_0,\ldots,x_{d-1})
                    \qquad\text{in }H .
\]
The reduced words $U,V$ involve $x_d,x_0$, respectively,
since $u\notin C$. The word for $\sigma^{-1}(u)$ in $A$ is
$U(x_0,\ldots,x_{d-1})$. Thus the presentation of $M$ is
\[
 \left\langle x_0,\ldots,x_{d-1},t\ \middle|\
 \begin{aligned}
 t^{-1}x_{i-1}t&=x_i &&(1\le i<d),\\
 t^{-1}U(x_0,\ldots,x_{d-1})t&=V(x_0,\ldots,x_{d-1}) .
 \end{aligned}
 \right\rangle .
\]
Eliminate $x_1,\ldots,x_{d-1}$ by the first set of relations.
Writing $a=x_0$ and $a_i=t^{-i}at^i$ gives
\[
               M=\gp{a,t\mid U(a_1,\ldots,a_d)
                                    =V(a_0,\ldots,a_{d-1})}.
\]
In particular $a_d$ here abbreviates a word in $a,t$.
For $d=1$ the relation is $t^{-1}a^m t=a^n$ with $mn\ne0$,
so Proposition~\ref{cyclic} applies. For $d\ge2$ this is
\eqref{G} and Theorem~\ref{twoword} applies directly. We need
no length bound on $U$ or $V$. Only the computation in $H$
in Proposition~\ref{step} will use induction on relator length.

\subsection{The comparison map}
In the present splitting $\rho:M\to G$ is onto, since $x_d$
is a conjugate of $x_{d-1}$ in $G$. We give two examples to
illustrate the distinction between $M$ and $G$.

\smallskip
\noindent\emph{A nontrivial kernel in the exceptional case.}
Let $d=2$ and
\[
                H=\gp{x_0,x_1,x_2\mid (x_0x_2)^2=x_1}.
\]
Put $b=x_0x_2$. Then $H$ is free on $x_0,b$, $x_1=b^2$ and
$x_2=x_0^{-1}b$. We claim that
\[
       J=\gp{x_1,x_2 x_1 x_2^{-1}}
         =\gp{x_1,x_0^{-1} x_1 x_0}.
\]
Indeed $x_2 x_1 x_2^{-1}=x_0^{-1}x_1x_0$, so these generators
belong to $J$. Conversely write a reduced word in $B$ as
\[
        x_1^{e_0} x_2^{\delta_1} x_1^{e_1}\cdots
                    x_2^{\delta_k} x_1^{e_k},\qquad \delta_i=\pm1 .
\]
For $k>0$ substitute $x_1=b^2$, $x_2=x_0^{-1}b$. No two
opposite $x_0$-letters cancel. Indeed, the intervening
$b$-exponent is
\[
         2e_i+\frac{\delta_i+\delta_{i+1}}{2}.
\]
For opposite signs $e_i\ne0$ by reducedness, and for equal
signs the exponent is odd.
Membership in $A=\gp{x_0,b^2}$ requires every intervening
and end exponent of $b$ to be even. The end exponents are $2e_0+(\delta_1-1)/2$ and
$2e_k+(\delta_k+1)/2$. Thus $\delta_1=1$, $\delta_k=-1$,
and successive signs are opposite. The word is therefore
a product of powers of $x_1$ and $x_2x_1x_2^{-1}$. For $k=0$
this is immediate. This proves the claim.

Writing $a=x_0$ as above, we get
\[
 \begin{aligned}
 M&=\gp{a,t\mid a_2 a_1 a_2^{-1}=a_0^{-1}a_1a_0},\\
 G&=\gp{a,t\mid (a_0 a_2)^2=a_1}.
 \end{aligned}
\]
Put $w=(a_0 a_2)^2a_1^{-1}$. Then $\rho(w)=1$, whereas
the homomorphism $M\to\Z$ taking $a$ to $1$ and $t$ to $0$
takes $w$ to $3$. Thus $a$ and $aw$ have the same nonidentity
image in $G$ and are not conjugate in $M$. In fact $M$ and $G$
have different abelianizations, $\Z^2$ and $\Z\oplus\Z/3\Z$,
respectively.

\begin{ex}\label{example}
Consider the group
\[
                   G=\gp{a,t\mid t^{-2}a^2t^2=a^3}.
\]
Here $d=2$ and $H=\gp{x_0,x_1,x_2\mid x_2^2=x_0^3}$,
where $x_i=t^{-i}at^i$. The group $H$ is the amalgamated
product of $\gp{x_0,x_1}$ and $\gp{x_1,x_2}$ with the free
subgroups on $x_1,x_0^3$ and $x_1,x_2^2$ identified. By the
normal form theorem $J=\gp{x_1,x_0^3}$. Thus the auxiliary
group \eqref{aux} has presentation
\[
              M=\gp{x_0,x_1,t\mid t^{-1}x_0t=x_1,\
                                      t^{-1}x_1^2t=x_0^3}.
\]
Eliminating $x_1$ recovers the original presentation of $G$.

Moreover, $\gp{a,t^{-2}}\cong\BS(2,3)$. Indeed $G$ is obtained
from $\gp{a,s\mid sa^2s^{-1}=a^3}$ by amalgamating $\gp s$
with $\gp{t^{-2}}$ in the infinite cyclic group $\gp t$.
Every malnormal subgroup containing this Baumslag--Solitar
subgroup contains $t$, since it contains $t^2$. Hence
$\M(G)=\{G\}$. Both the auxiliary group and the peripheral
subgroup give back $G$. This explains the need for a direct
proof of Theorem~\ref{twoword}.
\end{ex}

\subsection{Shortening the relator of the base}
An arbitrary change of free basis making an exponent sum zero
need not decrease the length of the relator. We use two bases
of the fundamental group of the same finite graph. One gives
the splitting and the other gives the induction parameter.

\begin{lem}\label{band}
Let $Q=\gp{x,y\mid R}$ with $R$ a nonempty cyclically reduced
word which is neither primitive nor a proper power. Then $Q$
has a splitting of the preceding form. The base $H$ has a
one-relator presentation with cyclically reduced relator of
length strictly less than $|R|$.
\end{lem}
\begin{proof}
Choose an epimorphism $\chi:F(x,y)\to\Z$ killing $R$.
By inverting and interchanging generators we may assume
$\chi(x)=m$, $\chi(y)=n$, with $0\le m\le n$ and
$\gcd(m,n)=1$. These changes preserve length. The covering
graph of the rose corresponding to $\ker\chi$ has vertices
the integers and edges labelled $x,y$ from $i$ to $i+m,i+n$,
respectively. Write $X[p,q]$ for the full subgraph on
the integers $p,\ldots,q$. Let $T$ be the translation of
the covering graph sending $i$ to $i+1$ and preserving labels.

Put $L=m+n-1$. For $m>0$ the graph $X[0,L]$ is a circuit.
Indeed addition of $m$ modulo $m+n$ traverses one $x$-edge
or the inverse of a $y$-edge at each step and visits every
vertex before returning. These are all the edges. This
includes the circuit of two parallel edges when $m=n=1$.
For $m=0$ one has $n=1$, $L=0$ and a single $x$-loop.

Let $x_0$ be the label of an oriented circuit in $X[0,L]$
based at zero and going once around it. Choose a simple arc $p$
from zero to one in this circuit, or the unit $y$-edge if $L=0$.
Write $t$ for the inverse of the label of $p$, so $\chi(t)=-1$.
For $i\in\Z$ put $x_i=t^{-i}x_0t^i$. These words are the
labels of the translates of the circuit joined to zero by
successive translates of $p$, using inverse paths on the
negative side.

We show that for $a\le0\le b$ the loops $x_a,\ldots,x_b$ form
a free basis of $\pi_1(X[a,b+L],0)$. Start with $a=b=0$.
For $L>0$ each extension at either end adds one vertex and two
edges. The new translate of the circuit passes once through each
new edge. In an extension on the right the joining path to the
initial vertex $b+1$ of this translate lies in the old graph,
since its last arc is $T^b p$.

In an extension on the left the joining path first reaches $a$
in the old graph. Its final arc is the inverse of $T^{a-1}p$
from $a$ to $a-1$. Conjugating the new circuit by this arc
and reducing within the circuit gives the same oriented circuit
based at $a$. Thus in either case, after changing the base point
within the circuit, the new loop traverses each new edge just
once and the rest of the joining path is in the old graph.
Extend a spanning tree of the old graph by one new edge.
The new loop has the form $u e^{\pm1}v$ in the resulting basis,
where $e$ corresponds to the other new edge and $u,v$ belong
to the old fundamental group. Replacing $e$ by this word still
gives a basis. If $L=0$ each extension adds a joining edge and
a loop at the new vertex, with the same conclusion.

Exhaustion shows that the $x_i$, $i\in\Z$, form a basis of
$\ker\chi$. Since $\chi(t)=-1$, the elements $x_0,t$ generate
$F(x,y)$ and hence form a basis by Hopficity. The same
interval argument after translation gives a basis for a
subinterval with its initial vertex as base point.

Cyclically permute $R$ so that its closed lift from zero has
minimum zero. Let $D$ be its maximum. For $D<L$ the graph
$X[0,D]$ is a forest, which cannot contain this nonempty
immersed closed path. For $D=L$ the path runs around the one
circuit a nonzero number of times. Since $x_0$ is primitive,
this makes $R$ primitive or a proper power. Thus $d=D-L\ge1$.

Let $\widehat R$ be a cyclically reduced representative of the
lift in the basis $x_0,\ldots,x_d$ of $\pi_1(X[0,D],0)$.
Omission of $x_d$ would put its conjugacy class in $X[0,D-1]$,
since $x_0,\ldots,x_{d-1}$ form a basis there. The subgroup
generated by $x_1,\ldots,x_d$ is carried by $X[1,D]$ with
change of base point along $p$, by the translated basis assertion.
Thus omission of $x_0$ would put the class in $X[1,D]$.
Both alternatives contradict uniqueness up to cyclic permutation
of the immersed closed path in its free homotopy class, since
the lift visits both $0$ and $D$.

The change of basis in $F(x,y)$ and introduction of the
conjugates of $x_0$ give
\[
 Q=\gp{x_0,\ldots,x_d,t\mid
      \widehat R=1,\ t^{-1}x_i t=x_{i+1}\ (0\le i<d)} .
\]
Put $H=\gp{x_0,\ldots,x_d\mid\widehat R}$. By the Freiheitssatz
the two blocks freely generate the associated subgroups of $H$.
Hence this is an HNN extension of the required form and $H$
embeds in $Q$ by Britton's lemma.

Finally the original lift traverses a non-loop edge since $D>0$.
Choose a spanning tree of $X[0,D]$ containing that edge. In the
corresponding free basis, deleting traversals of tree edges
and cyclically reducing gives length at most $|R|-1$.
Both presentations of $H$ are quotients of $\pi_1(X[0,D],0)$
by the normal closure of the same loop. Reading each basis in
the other gives the required changes of generators. The Magnus
subgroups used for the splitting are those of the presentation
with relator $\widehat R$.
\end{proof}

\section{Proof of the main results}\label{deduction}

\begin{proof}[Proof of Theorems~\ref{main} and~\ref{powersmain} for a fixed presentation using Theorem~\ref{twoword}]\leavevmode\newline
We first prove Theorem~\ref{powersmain}. A trivial or primitive
relator gives a free group, so Lemma~\ref{relative} applies with
empty peripheral family. This includes the torsion-free cases
on at most one generator. Otherwise the nonempty cyclically
reduced relator is not a proper power by the torsion theorem
\cite[Remark~2.9]{OL}.

For a presentation with $r$ generators and relator of length
$n$ use lexicographic induction on $(n,\epsilon)$, where
$\epsilon=0$ for $r=2$ and $\epsilon=1$ for $r>2$.
When $r=2$, Lemma~\ref{band} gives the splitting of
Section~\ref{two}. Its base $H$ is torsion-free since it embeds
in the given group. It has a presentation with shorter relator,
so induction gives its power algorithm in the shorter basis.
The change of generators in Lemma~\ref{band} gives this algorithm
in the splitting basis as well. For $M$ use the free group case,
Proposition~\ref{cyclic} or Theorem~\ref{twoword}, as appropriate.
Proposition~\ref{step} now applies. In particular, if $M$ is
isomorphic to the original group, it is the independent proof
of Theorem~\ref{twoword} in Sections~\ref{algs}--\ref{application} that supplies the
algorithm in the exceptional case $d\ge2$.

Now let $L=F/\ncl w_F$ be given on more than two generators,
where $|w|=n$. For $\pi(w)>2$ the group is hyperbolic and we
apply Lemma~\ref{relative} with the empty peripheral family.
For $\pi(w)=2$ use \cite[Theorem~4.1]{Rel} with the notation
of Section~\ref{geo}. The $w$-subgroup $P=K/\ncl w_K$ is proper in $L$,
since the abelianization of $F$ admits a nonzero homomorphism
to $\Z$ vanishing on $K$ and hence on $w$. Realize $K$ by
its finite based core graph over the rose of $F$. The word $w$
lifts to a closed path of length $n$. Collapsing a maximal tree
and cyclically reducing gives a two-generator presentation of
$P$ with relator of length at most $n$. The embedding recalled
in Section~\ref{geo} gives torsion-freeness of $P$. Even in
case of equality the induction parameter decreases from
$(n,1)$ to $(n,0)$. Apply Lemma~\ref{relative} to $L$ with
peripheral representative $P$. This completes the induction.

To decide ordinary conjugacy, check identities by the word
problem and otherwise test the two indices with exponent one
for connectivity. For groups with torsion the conjugacy problem
is decidable by Newman's theorem \cite[Theorem~4]{New}.
\end{proof}

\begin{cor}
Let $G$ be a finitely generated torsion-free one-relator group
and $D\in\M(G)$. The conjugacy problem is decidable in $D$,
and the rules \eqref{rules} can be computed for an arbitrary
finite list of nonidentity elements of $D$.
\end{cor}
\begin{proof}
The group $D$ is finitely generated by \cite[Theorem~A]{Rel}.
Fix words for its generators in the generators of $G$. By
malnormality every conjugator in $G$ between nonidentity
elements of $D$ belongs to $D$. The same applies to all
nonzero powers. Use Theorems~\ref{main} and~\ref{powersmain}
on the corresponding words in $G$.
\end{proof}

\section{Free groups and extensions by an infinite cyclic group}\label{algs}

We begin the proof of Theorem~\ref{twoword} with the algorithms
needed for the peripheral subgroups of \eqref{G}. For each group
under consideration we require four algorithms. These solve the
word problem, construct the rules \eqref{rules} for variable
finite lists, solve the mixed equation \eqref{mix} and compute
generators of the commensurator of a given nontrivial cyclic
subgroup. We shall use all four in passing from vertex groups to
the fundamental group of a graph of groups.
The mixed equation enters even in the construction of the power
rules. In a tree one must decide whether a power of an element of
a vertex group takes one incident edge to another. For cyclic edge
groups this is exactly a mixed equation in the vertex group.
In these calculations a conjugator from $x$ to $y$ means an
element $h$ such that $hxh^{-1}=y$.

\begin{lem}\label{freecyc}
The four algorithms exist uniformly for free groups of finite rank and
for $L=K\rtimes\gp t$, where $K$ is free of finite rank and conjugation
by $t$ induces a given automorphism $\phi:K\to K$.
\end{lem}
\begin{proof}
\emph{Free groups.}
Free reduction solves the word problem.
Write each nonidentity element as $u=c^l$, where $l>0$ and $c$
is indivisible, that is, not a proper power. Cyclic reduction
and the least period of a cyclic word give this expression.
The action on the Cayley tree shows that $\gp c$ is the full
stabilizer of the axis of $u$, hence is $\Cm(\gp u)$. Indeed
the action on the axis is free and $c$ has least positive
displacement in its direction. For $v=e^m$ written likewise,
test by cyclic reduction whether $c$ is conjugate to $e^\epsilon$,
$\epsilon=\pm1$. For each success include the rule with coefficients
\begin{equation}\label{rootrule}
        m/\gcd(l,m),\qquad \epsilon l/\gcd(l,m).
\end{equation}
A conjugator of powers takes one axis to the other and hence one
indivisible generator to the other up to sign. This proves completeness.

The cyclic coset calculation in the proof of
Proposition~\ref{mixedol} gives the mixed equation in free groups.
In what follows one can test membership in a cyclic subgroup
$\gp x$ by solving \eqref{mix} with the second base equal to $1$.

\smallskip
\noindent\emph{Orbit and conjugacy tests.}
For $K=1$ the group $L$ is infinite cyclic. Otherwise let
$\nu:L\to\Z$ be given by $\nu(K)=0$, $\nu(t)=1$ and use the normal
form $wt^l$, $w\in K$, with $tkt^{-1}=\phi(k)$ for $k\in K$.
We recall two tests. The orbit algorithm for free group
automorphisms \cite[Lemma~4.1]{Logan} decides if a nonnegative
iterate carries one conjugacy class to another. For exact equality,
extend the automorphism to $K*\gp d$ fixing a new letter $d$ and
append $d$ to both words. A cyclically reduced word with just this
occurrence of $d$ determines the reduced word preceding it. For
negative iterates use the inverse automorphism. To test for a positive
return, start at the first iterate and test for a nonnegative iterate
taking it back to the initial value. The least positive return, when
it exists, is found by iteration. The same procedure works for returns
up to inversion by testing both signs.

For conjugacy from $wt^l$ to $vt^l$ by $kt^j$, with $k,v,w\in K$
and $j$ fixed, the equation is
\[
                  k\phi^j(w)=v\phi^l(k).
\]
This is a twisted conjugacy problem \cite{BMMV}. To see the
algorithm directly, put $a=\phi^j(w)$ and define the automorphism
$\theta:K*\gp d\to K*\gp d$ by
\[
      \theta(h)=v\phi^l(h)v^{-1}\quad(h\in K),\qquad
      \theta(d)=va^{-1}d.
\]
The equation asks whether $\Fix(\theta)$ meets $Kd$. Compute a
basis of $\Fix(\theta)$ by \cite[Proposition~9.10]{FH} and in its
folded graph test for a based loop reading a word on the basis
of $K$ and its inverses followed by $d$. This is a finite
reachability test. If $l\ne0$, multiplication of the conjugator
on the right by powers of $wt^l$ permits restriction to
$0\le j<|l|$. If $l=0$, use the orbit test on conjugacy classes.
Different heights preclude conjugacy.

\smallskip
\noindent\emph{The mixed equation in $L$.}
First normalize \eqref{mix} to \eqref{xy} as in Lemma~\ref{mixedtree}.
If $x,y\in K$, solve $x^i y^{-j}=z$ in $K$ after checking $\nu(z)=0$.
Otherwise height gives a linear equation. Reject if this has no
integral solution. For its solutions write
$(i,j)=(i_0,j_0)+n(a,b)$, $n\in\Z$, with primitive step $(a,b)$.
Put $p=x^a$, $q=y^b$, $\omega=x^{-i_0}zy^{j_0}$. On $K*\gp d$ define
the automorphism $\psi:K*\gp d\to K*\gp d$ by
\[
 \psi(k)=pkp^{-1}\ (k\in K),\qquad \psi(d)=pq^{-1}d .
\]
It is an automorphism since $\nu(p)=\nu(q)$ and its restriction to
$K$ is an automorphism. Then $\psi^n(d)=p^nq^{-n}d$ for every integer
$n$. Thus we seek an iterate of $d$ equal to $\omega d$, with
$\omega\in K$ by the height equation. The integral times form the
empty set or a coset of the return subgroup of $d$. The exact
orbit and return tests compute this coset and hence the solutions
in $(i,j)$.

\smallskip
\noindent\emph{Powers of elements of height zero.}
For $u=c^l$ and $v=e^m$ in $K$ as above, conjugation in $L$
preserves indivisibility in $K$. Consequently \eqref{rootrule}
still applies with the conjugacy tests made in $L$.
The kernel of $\nu$ on $\Cm_L(\gp u)$ is $\gp c$.
Look for a positive iterate of $\phi$ carrying $c$ to a conjugate of
$c^{\pm1}$ in $K$. If one exists, adjoin to $c$ a lift of the least
positive such height correcting by a conjugator in $K$.

\smallskip
\noindent\emph{Powers of elements of nonzero height.}
Here we need a common bound on periods in $K$.
For $r=\rk K$ put
\[
                M=\operatorname{lcm}\{1,\ldots,2(r!)^2\}.
\]
For every automorphism $\alpha:K\to K$, every periodic
element of $\alpha$ is fixed by $\alpha^M$. To prove this, let $R$ be the ring of rational
formal power series in noncommuting variables $X_1,\ldots,X_r$.
Use the Magnus homomorphism $K\to R^\times$ taking each basis
element $x_i$ to $1+X_i$. This map is injective. In fact, for a nonempty reduced product of syllables
$x_{i_1}^{m_1}\cdots x_{i_h}^{m_h}$ with consecutive indices
distinct, the coefficient of $X_{i_1}\cdots X_{i_h}$ is
$m_1\cdots m_h\ne0$. Every syllable must contribute one letter
to this monomial.

The automorphism $\alpha:K\to K$ induces an automorphism
$R\to R$ by substitution, sending $X_i$ to the
expansion of the image of $x_i$ minus $1$. On each finite
truncation by degree the diagonal blocks are tensor powers of
the linear part. All eigenvalues belong to the splitting field
of its characteristic polynomial, of degree at most $r!$ over
$\Q$. A root of unity of order $n$ in this field satisfies
$\varphi(n)\le r!$, where $\varphi$ is Euler's function. Also
$n\le 2\varphi(n)^2$, since for a prime power $p^a$ the ratio
$\varphi(p^a)^2/p^a=p^{a-2}(p-1)^2$ is at least $1$ except
for $p^a=2$. The operator on the span of a periodic orbit has
finite order, so it is diagonalizable over $\mathbb C$ with
eigenvalues of orders dividing $M$. Its $M$-th power fixes the
truncated expansion at every degree. Injectivity proves the bound.

Suppose $a^n=b^n$ with $n>0$ and $\nu(a)=\nu(b)\ne0$. The element
$ab^{-1}\in K$ commutes with $a^n$. Applying the bound to
conjugation by $a$ gives commutation also with $a^M$, hence with
$a^g$ for $g=\gcd(n,M)$. Thus $a^g$ commutes with $b$, and
$(a^g b^{-g})^{n/g}=1$. Since $L$ is torsion-free, $a^g=b^g$.
For $x,y$ of nonzero height let $(i,j)$ generate the integral
solutions of $i\nu(x)=j\nu(y)$. Test conjugacy of $x^{ig},y^{jg}$
for every positive $g\mid M$ and retain the successful rules.
For any conjugate pair of nonzero powers we may invert both to
write their exponents as $(ni,nj)$ with $n>0$. Applying the
preceding calculation after conjugation proves completeness.
Elements of zero and nonzero height cannot have conjugate
nonzero powers.

If $\nu(x)\ne0$, any commensurator element conjugates a nonzero
power of $x$ to itself by height. The calculation therefore gives
$\Cm_L(\gp x)=C_L(x^M)$, the centralizer of $x^M$. Its intersection
with $K$ is the fixed subgroup of the automorphism
$K\to K$, $k\mapsto x^M k x^{-M}$. Compute a basis as above.
For a lift of the least positive height in the centralizer, apply
the twisted conjugacy test from $x^M$ to itself successively for
$1\le j\le |\nu(x^M)|$. At least one test succeeds since the
centralizer contains $x^{\pm M}$. Adjoin the first successful
lift to the basis.
\end{proof}

\section{Cyclic edge groups}
\begin{prop}\label{cyclic}
Let a finite connected graph of groups have torsion-free vertex
groups and trivial or infinite cyclic edge groups. If the four
algorithms are given for the vertex groups, they can be constructed
for the fundamental group.
\end{prop}
\begin{proof}
Use the mixed algorithms at the vertices for edge membership, rewriting
and \eqref{hit}, the last by solving $x^i f=g b^j$ for an incident
generator $b$. Trivial edges use $b=1$. This gives normal forms
and the word problem. Since the stabilizer of any segment
containing an edge is cyclic or trivial, Lemma~\ref{mixedtree}(i)
applies. The
fundamental group is torsion-free since a finite order element fixes
a vertex. Nonzero powers preserve the distinction between elliptic
elements and translations.

\smallskip
\noindent\emph{Elliptic elements.}
Conjugate the elliptic inputs into vertex groups. Give each incidence
of a nontrivial edge a separate index for the corresponding image of
its generator. Join the two indices of the same edge by the rule with
both coefficients $1$. Add the vertex rules, using disjoint auxiliary
indices for different vertices. To see completeness, let $hu^i h^{-1}
=v^j$ with both powers nontrivial and $u,v$ fixing vertices $o,o'$
respectively. Then $v^j$ fixes the path from $ho$ to $o'$. On each
edge it is a nonzero power of the corresponding edge generator in
the coordinates of that lift. At each vertex two successive powers,
including the endpoint powers, are conjugate in the vertex group
after the changes to vertex coordinates. These comparisons give a
path of rules. Conversely the edge relations and vertex conjugacies
realize every comparison between the indicated inputs.

\smallskip
\noindent\emph{Translations.}
We first compute all conjugators from $x$ to $y$ modulo left
multiplication by powers of $y$. Require equal translation lengths
and orient the two axes in the directions of translation. Choose an
edge $e$ on the axis of $x$ and match the path from $x^{-1}e$ to $e$,
including both edges, to each possible oriented segment of the
axis of $y$ modulo $\gp y$, with last edge $e'$ and first edge
$y^{-1}e'$. A conjugator must give one of these matches since
it takes the oriented axis of $x$ to that of $y$. The first edge
can be matched precisely when the oriented edges have the same
image in the quotient. After this match all candidates have
the form $h c^i$, with $\gp c$ its source stabilizer, possibly
trivial. At each subsequent vertex the residual cyclic group fixes
the prefix. Apply $h^{-1}$ to the next target edge. For the
source edge and its proposed match of the same type, written
as cosets
$f\gp b,g\gp b$, solve $c^i f=g b^j$ in vertex coordinates.
Different types or an empty solution set eliminate the match.
For one solution $(i_0,j_0)$ replace $h$ by $hc^{i_0}$. If the
projection of the difference subgroup on the first coordinate
is $r\Z$, replace $c$ by $c^r$. A difference $(r,m)$ gives
$c^r=f b^m f^{-1}$ in the old coordinates, so the new generator
can also be written at the next vertex.

After the last update $h$ matches the whole segment and $c$
generates its pointwise stabilizer, with $c=1$ if this stabilizer
is trivial. The condition that $hc^i$ conjugate $x$ to $y$ is
\[
 c^i(xcx^{-1})^{-i}=h^{-1}yh x^{-1}.
\]
Here $c$ fixes $e$ and $x^{-1}e$, so $xcx^{-1}$ fixes $e$.
The right side fixes $e$ by the two endpoint matches. This leaves
a linear equation in the cyclic stabilizer of $e$, giving all
conjugators modulo left multiplication by powers of $y$.

If $a^n=b^n$, $n>0$, for translations, then $a,b$ have the same
axis and displacement. Thus $ab^{-1}$ belongs to the pointwise
kernel of the axis, a subgroup of a cyclic edge group. Both squares
centralize this kernel since each translation normalizes it.
In particular $a^2 b^{-2}$ commutes with $b^2$, whence $a^2,b^2$
commute and are equal by torsion-freeness. For odd $n$ this also
gives $a=b$. For two translations $x,y$ with lengths $l_x,l_y$
put $d=\operatorname{lcm}(l_x,l_y)$ and take
$(i,j)=(d/l_x,\pm d/l_y)$. Test the pairs $x^i,y^j$ and
$x^{2i},y^{2j}$ and retain each successful rule. Any exponents
giving conjugacy are a common nonzero multiple of one such $(i,j)$
by translation lengths. After conjugation the preceding argument
applies, proving completeness for both even and odd multiples.

For a translation $x$ its cyclic commensurator is the normalizer
of $\gp{x^2}$. Indeed translation length forces equality of the
absolute exponents in any comparison of $x$ with itself, and the
square calculation applies after conjugation and a possible
inversion. Use the conjugators from $x^2$ to $x^{\pm2}$. For
each nonempty family $h_0\gp{c^r}$ take $h_0,c^r$, and include
$x^2$. All are in the normalizer and the description of the
families proves that they generate it.

\smallskip
\noindent\emph{Commensurators for elliptic elements.}
Conjugate a given nonidentity elliptic element $u$ into a vertex
group. Form a finite graph
with one vertex for $u$ and one for each incidence of a nontrivial
edge group, labelled by its generator in the corresponding vertex
group. Join two labels at the same vertex of the original graph
when some nonzero powers are conjugate in that vertex group. Label
this connection by one such conjugator, directed from the first
cyclic subgroup to the second, with inverse on reversal. Also join
opposite incidences of each edge, using the element identifying
their images in a presentation with spanning tree. All these labels
are computable by the vertex rules and enumeration.

In the component of $u$ choose spanning tree paths from $u$.
If the labels in traversal order on the path to $i$ are
$g_1,\ldots,g_l$, put $h_i=g_l\cdots g_1$, with the empty
product equal to $1$. Then $h_i\gp u h_i^{-1}$ is commensurable with
the cyclic subgroup at $i$. Take $h_i^{-1}J_i h_i$ for each local
commensurator $J_i$ of the label at $i$ in its vertex group.
For each connection $i\to j$ of label $g$ in this component take
$h_j^{-1}g h_i$ as well. By transitivity of commensurability all
these groups and elements lie in $\Cm(\gp u)$. They generate
it. Indeed for $a$ commensurating $\gp u$ a nonzero power of $u$
fixes the path from its chosen vertex to the translate by $a$.
Write $a=a_0s_1a_1\cdots s_l a_l$ in path normal form,
where $s_i$ identifies the arriving edge image with the departing
one by conjugation. Read the factors from right to left, starting
with $a_l$ and traversing the edges in reverse order. At each vertex the
two successive cyclic subgroups, including the endpoint labels,
are commensurable after conjugation by the vertex syllable, since
they contain the same nontrivial power in tree coordinates. Thus
the path gives a closed walk in the finite graph, with each local
conjugator differing from the chosen one on the right by an element
of $J_i$. A stationary step at the same incidence is a multiplier
in $J_i$. This includes a path of length zero. Inserting $h_i h_i^{-1}$
between successive factors proves the assertion. Conjugate the answer
back to the original coordinates.
\end{proof}

\section{A bipartite graph of groups}\label{block}
A generalized Baumslag--Solitar group here is the fundamental group
of a finite connected graph of infinite cyclic groups. We use its
given tree, allowing nonreduced graphs. Proposition~\ref{cyclic}
applies to these groups.

Consider a finite connected bipartite graph of groups. Write $A$ for
a typical vertex group of the first type, $L$ for one of the second.
Give each vertex group $H$ a homomorphism $\eta_H:H\to\Z$ agreeing
on the images of every edge group. These maps extend to a height
homomorphism $\eta$ from the fundamental group to $\Z$ by sending
the stable letters outside a spanning tree to zero. Write $\eta$
also for the restrictions. The edge groups have presentations
\[
 E=\gp{b,s\mid sbs^{-1}=b^\epsilon},\qquad
 \epsilon=\pm1,\qquad \eta(b)=0,\quad \eta(s)>0 .
\]
At an endpoint we use $b,s,E$ also for their images. Impose the
following conditions.
\begin{enumerate}
\item[(a)] $A$ is a generalized Baumslag--Solitar group with tree
$T_A$. Height vanishes on its cyclic vertex groups. For each
incidence, $b$ is elliptic in $T_A$ and $E$ is the full setwise
stabilizer in $A$ of the axis $\lambda$ of $s$. Distinct incidences
give axes in distinct $A$-orbits.
\item[(b)] $L=K\rtimes\gp t$ as in Lemma~\ref{freecyc}, with
$\eta(K)=0$ and $\eta(t)>0$. For each incidence $b$ is indivisible
in $K$, $E=\Cm_L(\gp b)$, and the cyclic subgroups for distinct
incidences belong to distinct $L$-orbits under conjugation.
\end{enumerate}
We distinguish the tree of this bipartite graph, denoted by $\Delta$,
from the trees $T_A$.

\begin{lem}\label{check}
Membership in each edge image, with rewriting in $b,s$, is decidable.
At $L$ one can decide whether a given maximal cyclic subgroup of
$K$ is conjugate in $L$ to $\gp b$. At $A$ one can decide whether
a given translation axis in $T_A$ can be taken to $\lambda$ by
an element of $A$. In both tests a positive answer gives such an
element. Moreover one can compare an incident axis, or any translate
of it, with an arbitrary translation axis for equality, and compute
their mutual projections when they are distinct.
\end{lem}
\begin{proof}
An edge element has a unique form $b^i s^j$. Height determines
$j$, and cyclic membership after multiplication on the right by
$s^{-j}$ determines $i$.

At $L$ let $u$ generate the given maximal cyclic subgroup of $K$.
An element taking $\gp b$ to $\gp u$ by conjugation takes $b$
to $u^{\pm1}$. Multiplication on the right by powers of $s$
permits us to write that element as $kt^i$ with $k\in K$ and
$0\le i<\eta(s)/\eta(t)$. Test whether $t^i b t^{-i}$ is conjugate
to $u^{\pm1}$ in $K$ for each such $i$.

At $A$ the element $s$ translates since its height is nonzero.
The elliptic element $b$ commutes with $s^2$, hence fixes $\lambda$
pointwise. At $v\in\lambda$ write $A_v=\gp c$ and $b=c^q$.
If $c^i$ fixes $[v,s^a v]$ with $a\ne0$, then
\[
       s^{-a} c^i s^a=c^{\epsilon^a i}.
\]
Indeed the left hand side is in $A_v$ and the $q$-th powers agree.
Thus $c^i$ fixes $s^{na}v$ for every $n\in\Z$ and so fixes
$\lambda$ pointwise.

Any translation axis sharing a ray with $\lambda$ equals $\lambda$.
Take powers $H$ of the other translation and $S$ of $s$ with equal
step towards the common end. Then $S^{-1}H$ fixes $[w,Sw]$ for a
vertex $w$ sufficiently far on the common ray. Hence it fixes
$\lambda$ pointwise. It follows that $H$ acts as $S$ on
$\lambda$, so $\lambda$ is also the axis of $H$. This gives a
finite equality test. At a vertex $w$ on $\lambda$ test membership
on the other axis by displacement. For powers with the same absolute
step try the two signs and check $Hw=Sw$, $H^2w=S^2w$. These
equalities suffice since $S^{-1}H$ then fixes both $w$ and $Sw$.
The argument applies also to a translate of $\lambda$.

For distinct axes of which one is such a $\lambda$, the projection
of either onto the other is a finite interval, the intersection or
one endpoint of the bridge. Project one vertex to the other line
by decreasing distance along that line to its minimum. Test if the
projected vertex belongs to the first line. If so, extend the common
interval both ways until the first failures. This terminates by
the ray assertion. Otherwise the projected vertex is one endpoint
of the bridge between the lines. Project this vertex back to the first
line to obtain the other endpoint.

Finally, to take a given translation axis to $\lambda$, map one of
its vertices to the finitely many vertices of a fundamental interval
for $s$ on $\lambda$. At each possible image $w$ find one element
$g$ making the vertex match using the orbit in the given quotient.
All choices are $c^i g$ with $A_w=\gp c$. Since $b=c^q$ fixes
$\lambda$, only $i$ modulo $|q|$ are needed. Apply the axis test.
This supplies the required decision and a witness.
\end{proof}

\begin{lem}\label{three}
The pointwise stabilizer of every reduced path of length three in
$\Delta$ is trivial. For each nonidentity element elliptic on
$\Delta$ one can compute a fixed vertex equivariantly under
conjugation and unchanged on taking any nonzero power.
\end{lem}
\begin{proof}
At a vertex of type $A$ distinct edges correspond to distinct axes
in $T_A$, by fullness and the orbit condition. An element of nonzero
height fixing an edge acts on its associated axis as a nonzero
power of the corresponding $s$, since $b$ fixes that axis pointwise.
A translation has just one axis. At a vertex of type $L$ the full
stabilizer of $\gp b$ under conjugation is $E$, since $E$ normalizes
$\gp b$ and contains every normalizer element by (b). Thus distinct
edges correspond to distinct maximal cyclic subgroups of $K$.
A nonidentity element of height zero belongs to at most one of
them, hence fixes at most one incident edge. A path of three
edges has one internal vertex of each type, so no nonidentity
element can fix this path pointwise.

If the element has nonzero height prefer a fixed vertex of type
$L$, and at height zero prefer one of type $A$. There is at most
one preferred vertex, since a path joining two would give two fixed
edges at an intermediate vertex of the other type. If the initially
found vertex is of the other type, test for a fixed incident edge.
At nonzero height in $A$ this asks whether the axis of the element
is a translate of an incident axis, by (a). At height zero in $L$
it asks whether the maximal cyclic overgroup of the element in $K$
is conjugate in $L$ to an incident subgroup $\gp b$, by (b).
Lemma~\ref{check} gives these tests and the corresponding fixed
edge on success. Take its other endpoint. If no such edge exists,
the initial vertex is the only fixed vertex. The two objects used
in the tests, the axis and the maximal cyclic overgroup, are unchanged
by taking nonzero powers. Thus failure persists under powering, and
on success uniqueness preserves the choice. The characterization
of the chosen vertex also proves equivariance.
\end{proof}

\begin{prop}\label{bip}
The four algorithms exist uniformly for these bipartite graphs.
\end{prop}
\begin{proof}
Normal forms follow from Lemma~\ref{check}. For elliptic inputs,
first separate zero from nonzero height. By Lemma~\ref{three}
each conjugator of powers must match the selected vertices. Move
these to orbit representatives. For each representative the problem
reduces exactly to the vertex rules, with separate auxiliary
indices for each list. In particular the cyclic commensurator
fixes the chosen vertex, so one computes it there by the vertex
algorithm and conjugates the answer back.

\smallskip
\noindent\emph{Translations on $\Delta$.}
Consider translations of equal length. On the oriented axis of the
first choose a vertex of type $A$ and match it to each vertex of
the same orbit on the second axis modulo powers of the second
translation. In common vertex coordinates we have to match the
ordered pair of adjacent edges, hence two distinct internal axes
$\lambda,\mu$ to $\lambda',\mu'$. Require matching edge types.
All matches of the first edge have the form
\[
                (b')^j(s')^n g_0,
\]
where $g_0$ is one match and $b',s'$ generate the stabilizer of
the first target edge. To obtain $g_0$, for example, take $r'r^{-1}$
if the two edges are represented by $rE,r'E$ in these coordinates.
The projection of $g_0\mu$ on $\lambda'$ must go to
that of $\mu'$ on $\lambda'$. Both are finite nonempty intervals.
The power of $b'$ fixes the line pointwise. Hence $n$ is forced
or impossible.

With this $n$, matching the second edge has the form
\[
             (b')^j f=f' b_2^k s_2^l
\]
in $A$, where $f,f'$ give the two cosets after the fixed part of
the match, and $b_2,s_2$ generate the second incident edge image.
Height determines $l=(\eta(f)-\eta(f'))/\eta(s_2)$, which
must be integral. We solve the mixed equation in $A$
\[
                 (b')^j(f s_2^{-l}) b_2^{-k}=f'.
\]
The order of the factors in $b_2^k s_2^l$ matters when $s_2$
inverts $b_2$. Both projections of the
homogeneous solution subgroup are injective since the two bases
have infinite order. In particular it is cyclic or trivial.

For two solutions $(j,k)$ and $(j_0,k_0)$ the corresponding matches
differ by left multiplication by
\[
          (b')^{j-j_0}=f'b_2^{k-k_0}(f')^{-1}.
\]
The right side writes this difference in the stabilizer of the
second target edge, so we can transport a generator of the
difference subgroup to the next vertex, of type $L$. It still
has height zero. Match one further edge there, using the same
height and mixed equation calculation with this generator in
place of $b'$. There is now at most one match by
Lemma~\ref{three}, since the quotient of two matches would
fix the three consecutive edges. Test this candidate on the
original conjugacy equation. A singleton at any earlier step
can also be tested directly.

This gives all conjugators modulo powers of the target. If
$a^n=b^n$ for translations $a,b$ and $n>0$, then their axes
and signed displacements coincide. Their quotient fixes the
axis pointwise and is trivial by Lemma~\ref{three}. As in
Proposition~\ref{cyclic}, reduce the translation lengths to
their least common multiple and try both signs on the second
power. Here the equal power argument shows that these tests
alone give all the rules. The cyclic commensurator of a
translation $x$ is the full stabilizer of its axis. Indeed
commensuration preserves the axis, and its stabilizer acts
faithfully on the line by Lemma~\ref{three}. It contains no
reflection by torsion-freeness, so it is infinite cyclic and
centralizes $x$. Compute the conjugators from $x$ to itself
modulo $\gp x$. For each representative reduce the signed
displacement to $[1,l_x]$, where $l_x$ is the translation length
of $x$, by multiplying by a power of $x$. A representative of
least resulting displacement generates the commensurator.

\smallskip
\noindent\emph{Powers acting on incident edges.}
It remains to verify \eqref{hit}. At $L$ the incident group is
the normalizer of $\gp b$, since $b$ is indivisible in $K$.
Thus $x^i fE=gE$ is equivalent to
\[
        x^i(fbf^{-1})x^{-i}=gb^{\pm1}g^{-1}.
\]
Use the exact orbit test in $K$ for conjugation by $x$ and its
inverse. Compute the least positive return up to sign, if any,
as in Lemma~\ref{freecyc}. If a solution exists, this return
generates the subgroup of differences, which is trivial in
the absence of a positive return.

At $A$ the test is $x^i f\lambda=g\lambda$.
If $x$ is elliptic in $T_A$, a positive power belongs to
$f\gp b f^{-1}$, since cyclic vertex stabilizers are commensurable
along every finite path. Find one by enumeration and test all
residues modulo this power's exponent. Let $N$ be this positive exponent
and $R$ the set of successful residues in $\{0,\ldots,N-1\}$.
If $R\ne\varnothing$, choose $r_0\in R$. The answer is
\[
      r_0+\gcd\bigl(N,\{r-r_0\mid r\in R\}\bigr)\Z,
\]
since the solutions form a coset of a subgroup containing $N\Z$. If $x$ translates, compare
both lines with the axis of $x$ by Lemma~\ref{check}. If either
equals that axis, both must equal it and then every exponent works.
If neither does, the projection of $f\lambda$ on the axis must be
taken to the projection of $g\lambda$. These nonempty finite
intervals determine at most one $i$, which we verify directly.
Now Lemmas~\ref{three} and~\ref{mixedtree}(ii) give the mixed algorithm.
\end{proof}

\subsection{The class of groups used below}
Let $\D$ be the smallest class containing finitely generated free
groups, the groups $L$ of Lemma~\ref{freecyc} and the fundamental
groups of the bipartite graphs of groups satisfying (a) and (b),
and closed under taking fundamental groups of finite connected
graphs of groups with trivial or infinite cyclic edge groups.
A description specifies the finite construction, including bases,
graphs, spanning trees, heights, automorphisms and images of edge
generators.

\begin{thm}\label{class}
Given a description of a group in $\D$, one can solve the word
problem, compute the rules \eqref{rules}, solve \eqref{mix} and
compute generators of the commensurator of any nontrivial cyclic
subgroup.
\end{thm}
\begin{proof}
The initial groups are torsion-free and have the four algorithms
by Lemma~\ref{freecyc} and Proposition~\ref{bip}. Apply
Proposition~\ref{cyclic} successively along the construction.
\end{proof}

For a fixed group in $\D$ one can choose such a description and
fix the changes of generators in both directions.
The preceding result requires no procedure for recovering a
description from an arbitrary finite presentation.

\section{Two-word presentations and local intersections}\label{twoletter}

We return to the group $G$ of \eqref{G}. To prove
Theorem~\ref{twoword} we shall show that the members of $\M(G)$
belong to $\D$. The first step is to understand how cyclic subgroups
can fix several edges at a vertex of a free base splitting of $G$.

Put $F=F(x_0,\ldots,x_{d-1})$, $X=x_{d-1}$ and $Y=x_0$.
Write $S=U(x_0,\ldots,x_{d-1})$ and abbreviate
$V(x_0,\ldots,x_{d-1})$ to $V$. In $F$ set
\[
 \begin{aligned}
 C&=\gp{x_0,\ldots,x_{d-2}}, & D&=\gp{C,S},\\
 B&=\gp{x_1,\ldots,x_{d-1}}, & R&=\gp{B,V}.
 \end{aligned}
\]
The Kurosh subgroup theorem gives $C$ as a free factor of $D$. Since $S\notin C$,
the rank increases by one, and the displayed generators form a
basis by Hopficity. The same argument applies to $R$. Hence there
is an isomorphism $\alpha:D\to R$ taking $x_i$ to $x_{i+1}$ for
$i<d-1$ and $S$ to $V$. Identifying $x_i$ with $a_i$ gives
\[
 G=\gp{F,t\mid t^{-1}ut=\alpha(u),\ u\in D}.
\]
In particular $G$ is torsion-free. In the Bass--Serre tree $T$ the
edge $gD$ goes from $gF$ to $gtF$. The homomorphism $\chi:G\to\Z$
vanishes on $F$ and takes $t$ to $1$. Thus $\chi(g)$ gives a height
on $gF$ increasing by one on every oriented edge.

We write $G_v$ for the stabilizer of a vertex or edge $v$ of $T$
and omit the subscript in $\Stab_G(W)$ and $\Fix_G(W)$. A \emph{turn} here consists of two distinct edges with the
same initial vertex or the same terminal vertex. A line is a two-sided
infinite geodesic. It is \emph{directed} if it can be traversed
following the arrows. For such a line put
\[
 K_\ell=\Fix(\ell),\qquad L_\ell=\Stab(\ell).
\]
The action of $L_\ell$ on $\ell$ is by translations with displacement
given by $\chi$, so $K_\ell$ is the kernel of $\chi|_{L_\ell}$.

Let $\mathcal Z$ be the set of commensurability classes of infinite
cyclic subgroups generated by elliptic elements of $G$ acting on $T$.
Two such subgroups are commensurable if their intersection is nontrivial.
We say that $u$ represents $z$ if $\gp u$ belongs to $z$. Put
\[
 Y_z=\bigcup_{j\ge1}\Fix_T(u^j),\qquad
 C_z=\Cm_G(\gp u)=\Stab_G(z),
\]
where $\Fix_T(u^j)$ is the fixed subtree and $G$ acts on the classes by
conjugation. Taking common multiples shows that $Y_z$ is a subtree
and is independent of the representative. Moreover $gY_z=Y_{gz}$.

For any vertex or edge $v$ in $Y_z$ take $j>0$ with $u^j\in G_v$.
Then
\begin{equation}\label{classcell}
 G_v\cap C_z=\Cm_{G_v}(\gp{u^j}) .
\end{equation}
This is the maximal cyclic subgroup of $G_v$ containing $u^j$,
since $G_v$ is free and its maximal cyclic subgroups are malnormal.
Every nonidentity elliptic element of $C_z$ represents $z$, since
it fixes the projection of a fixed vertex to $Y_z$.
Consequently the classes with $v\in Y_z$ correspond bijectively
to the maximal cyclic subgroups of $G_v$.

\subsection{Intersections at a turn}\label{turnincidence}

Consider more generally a free group $F=C*\gp X$ of finite rank,
$S\in F\setminus C$ and $D=\gp{C,S}$. For a maximal cyclic subgroup
$L$ of $F$ put
\[
 I(L)=\{fD\in F/D\mid L\cap fDf^{-1}\ne1\}.
\]
Form the bipartite graph on the cosets $fD$ and the subgroups $L$
with $|I(L)|\ge2$, joining each such $L$ to all members of $I(L)$.
The group $F$ acts by left multiplication on the cosets and
conjugation on the subgroups.

\begin{prop}\label{turnforest}
This graph is a forest. The subgroup $D$ fails to be malnormal
if and only if there exists $c\in C$ satisfying one of the
following conditions, with $p$ not a proper power in $F$.
\begin{enumerate}
\item[\rm(i)] $Sc=p^m$, where $m\ge2$ and $p$ is not conjugate into $C$.
\item[\rm(ii)] $Sc=bp^mb^{-1}$, where $1\ne p\in C$, $b\notin C$ and $m\ge1$.
\end{enumerate}
In that event $c$ is unique, all subgroup vertices are conjugate
to $\gp p$, and the stabilizer $J$ of the component of $D$ and
the neighbors of $\gp p$ are given by
\[
 \begin{array}{lll}
 {\rm(i)} & J=\gp{C,p}, & I(\gp p)=\{p^jD\mid 0\le j<m\},\\
 {\rm(ii)} & J=\gp{C,b}, & I(\gp p)=\{D\}\cup\{p^jb^{-1}D\mid 0\le j<m\}.
 \end{array}
\]
The coset vertices in the component of $D$ are exactly $J/D$.
\end{prop}

\begin{proof}
First we prove uniqueness. Suppose $Sc_1=y^m$ and $Sc_2=z^n$
are two expressions of the indicated kinds, writing $y=bpb^{-1}$
in case (ii) and likewise for $z$. If $c_1\ne c_2$, then
\[
                  w=y^{-m}z^n=c_1^{-1}c_2\in C\setminus\{1\}.
\]
By the Kurosh subgroup theorem $H=\gp{y,z}$ has $H\cap C$ as a
nontrivial proper free factor. Thus $y,z$ freely generate $H$ and
$H\cap C$ is cyclic. Killing $w$ in $H$ gives either an infinite
cyclic group or the free product of an infinite cyclic group with
a nontrivial finite cyclic group. If $m,n\ge2$ the quotient
$\gp{y,z\mid y^m=z^n}$ has the nontrivial central element $y^m$
of infinite order, as seen by mapping $y,z$ to $n,m$ in $\Z$.
It also maps onto the nonabelian free product of cyclic groups of
orders $m,n$. This rules out both possibilities.

By symmetry we may now suppose $m=1$. Then $y$ is conjugate into
$C$ and lies outside $C$. If $n=1$ as well, $y,z$ fix vertices
other than $C$ in the tree of $C*\gp X$. Since $y^{-1}z$ is
elliptic, the two fixed vertices coincide. But $w$ would then fix
that vertex and $C$, contrary to triviality of edge stabilizers.
If $n>1$, consider $H\cap C$ and $H\cap bCb^{-1}$, with
$y=bpb^{-1}$. These cyclic free factors are generated by $w$ and
$y$, respectively, since both elements are primitive in $H$.
They represent distinct double cosets in $H\backslash F/C$,
as the two generators are independent in the abelianization of $H$.
By Kurosh they are therefore simultaneous free factors up to
conjugacy. Their images must form a basis of the abelianization,
whereas the absolute determinant is $n$.

Suppose now that $u\notin D$ and $uv=wu$ for some
$v,w\in D\setminus\{1\}$. Write $K=\gp{D,u}$. It has $C$ as a
proper free factor. A basis of $C$ together with $S,u$ satisfies a
nontrivial relation, since $uv u^{-1}w^{-1}$ is nontrivial in
the free product of $D$ with a new cyclic group on $u$. Hopficity
therefore gives $\rk K=\rk C+1$, so $K=C*\gp r$ for some $r$.

\smallskip
\noindent\emph{Suppose $w$ is not conjugate into $C$ in $K$.}
Let $q$ be the maximal root of $w$ in $K$, let $N$ be its normal
closure, and let $\pi:K\to K/N$ be the quotient map. A cyclically
reduced conjugate of $q$ involves $r$, so $\pi$ is injective on
$C$ by the Freiheitssatz. Since $q$ is not a proper power,
Brodski\u{\i}'s theorem \cite[Theorem~3.1]{Howie} gives local
indicability of $K/N$. Thus each nontrivial finitely generated
subgroup maps onto $\Z$.

Let $\mathcal D_K$ be the universal division ring of fractions of
$\Q[K]$ and $\mathcal D_N$ the division subring it contains
generated by $\Q[N]$. Choose lifts $t_g\in K$ of the elements
$g\in K/N$, with $t_1=1$. By the Lewin property of $\mathcal D_K$ \cite{JZ},
the multiplication map
\[
 \mathcal D_N\otimes_{\Q[N]}\Q[K]\longrightarrow\mathcal D_K,
 \qquad d\otimes a\longmapsto da
\]
is injective. Since the $t_g$ form a basis of $\Q[K]$ as a left
$\Q[N]$-module, the sum
\[
                 E=\bigoplus_{g\in K/N}\mathcal D_N t_g
                     \ \subseteq\ \mathcal D_K
\]
is direct. Normality of $N$ makes this a graded ring containing
$\Q[K]$. If $AB=1$ in $E$, each factor is homogeneous.
Indeed some degree $g$ in the support of $A$ has $g^{-1}$ in that
of $B$. Replacing $A,B$ by $At_g^{-1},t_g B$ puts $1$ in both
supports. If together they generate a nontrivial subgroup of $K/N$,
map that subgroup onto $\Z$. In the resulting integer grading
the largest and smallest degrees add under multiplication, since
the ring has no zero divisors. Hence both supports have width
zero and map to $0$, contradicting surjectivity.

Use the Fox derivative $\partial:K\to\Q[K]$ vanishing on $C$
with $\partial(r)=1$ and $\partial(xy)=\partial(x)+x\partial(y)$.
Put $a=\partial(S)$ and let $Ea$ be the left ideal generated by
$a$. The induced derivation $\delta:K\to E/Ea$ into the quotient
left module vanishes on $C$ and $S$, hence on $D$.
The relation $uv=wu$ now gives $(w-1)\delta(u)=0$.
Since $w-1$ is invertible in $\mathcal D_N$, this gives
$\delta(u)=0$, whence $\delta$ vanishes on $K$. Applying this to
$r$ gives $1\in Ea$. Thus $a$ is homogeneous.

In the reduced word for $S$ in the basis of $C*\gp r$, add the
prefix just before each $r$ and subtract the prefix ending at
each $r^{-1}$ to obtain $a$. These prefixes are distinct by
reducedness. Since $\Q[K]$ embeds in $E$, no nonempty collection
of these signed terms can sum to zero. Thus homogeneity gives
the same image under $\pi$ for all prefixes in the sum.
There are at least two occurrences of
$r^{\pm1}$, since a single occurrence would give $D=K$.
Opposite consecutive signs would kill a nontrivial intervening
word $h\in C$ under $\pi$, since the quotient of the corresponding
prefixes is $rhr^{-1}$ or $h$. Thus all signs agree, and we may
take them positive by inverting $r$. Indeed in the negative case
the prefixes ending at $r^{-1}$ are all multiplied on the right by
$r$ to give the prefixes before the new positive letter. Their
images are still equal. The equality of prefix images
then gives $\pi(rh)=1$ for each intervening word $h\in C$.
Injectivity on $C$ makes all these words equal. We obtain
\[
 S=c_0(rh)^k c_1,\qquad c_0,c_1\in C,\quad k\ge2 .
\]
With $c=c_1^{-1}c_0^{-1}$, the element $Sc$ is a proper power,
and $K$ is generated by $C$ and the root $c_0rh c_0^{-1}$ of $Sc$.
If the maximal root in $F$ is conjugate into $C$, we obtain (ii).
Otherwise we obtain (i).

\smallskip
\noindent\emph{Suppose $w$ is conjugate into $C$ in $K$.}
Then so is $v$. In the basis of $C*\gp r$, remove the initial and
terminal $C$-words of $S$ and cyclically reduce the remainder.
This gives $S=c_0 h y h^{-1}c_1$ as a reduced concatenation with
$c_0,c_1\in C$ and $y$ cyclically reduced. The folded graph of $D$
consists of the bouquet for $C$ at the base vertex and a circle
labelled $y$ attached by a path labelled $h$, possibly of length
zero. Indeed the stripped word starts and ends in $r^{\pm1}$,
and cyclic reduction leaves no fold at the junction with the circle.

A cyclically reduced circuit labelled in $C$ lies in the bouquet
unless the extra circle is labelled in $C$. If every such circuit
lies in the bouquet, cyclic reduction of the loops for $v,w$
conjugates both into $C$ by elements of $D$. Malnormality of $C$
would give $u\in D$. Thus $1\ne y\in C$ and with
$c=c_1^{-1}c_0^{-1}$ we have $Sc=(c_0h)y(c_0h)^{-1}$, giving (ii).
Moreover $v,w$ are each conjugate in $D$ into $C$ or into $\gp{Sc}$.
Indeed the two possible circuits lie in the bouquet or on the
extra circle, and one can use the path $c_0h$ to reach that circle,
followed by a suitable initial arc.

\smallskip
We have proved existence when malnormality fails. For any expression
(i) or (ii) define $J$ as in the statement. We claim
\[
               D\cap uDu^{-1}\ne1\quad\Longrightarrow\quad u\in J.
\]
For $u\notin D$ use the preceding calculation and uniqueness of $c$.
In the first case of the calculation every root of $Sc$ in $F$
lies in $\gp p$ in (i) or in $b\gp p b^{-1}$ in (ii). Hence
$K\le J$. In the second case both $v,w$ are conjugate into $C$
by elements of $J$, since $\gp{Sc}\le bCb^{-1}$. Malnormality of
$C$ in $F$ again gives $u\in J$.

It remains to compute inside $J$. A basis of $C$ and the extra
generator indicated for $J$ form a free basis by the same rank
argument as for $D$. In (i) we have $D=C*\gp{p^m}$ and
\[
                        J=D*_{\gp{p^m}}\gp p .
\]
In (ii) we have $D=C*\gp{Sc}$ and $J=C*\gp b$. Use two vertices
$D,\gp p$ and two edges between them. The first edge group
$\gp p$ maps into $C\le D$ by inclusion and identically onto
$\gp p$. The second edge group $\gp{p^m}$ maps into $\gp p$ by
inclusion and into $D$ by $p^m\mapsto Sc$. Taking the first edge
as spanning tree gives $\gp{D,b\mid bp^mb^{-1}=Sc}=J$ by
eliminating $Sc$ from the basis of $D$.

In either Bass--Serre tree distinct edges incident at a vertex of
type $D$ have stabilizers with trivial intersection. The indicated
cyclic subgroups are maximal cyclic in $D$, and in (ii) they lie
in different free factors. Hence two distinct coset vertices fixed
by a common nonidentity element are at distance two. Conversely
all neighbors of a vertex of type $\gp p$ have a common nontrivial
stabilizer, since each incident edge group has finite index in
$\gp p$ and the indices divide $m$. The neighbors of $\gp p$ are
exactly the displayed cosets, with $b^{-1}D$ the other endpoint
of a lift of the second edge in (ii). There are at least two
neighbors, proving failure of malnormality in both cases.

Identify vertices of type $\gp p$ with their stabilizers, which
are maximal cyclic in $F$. This is injective even over all translates
of the tree indexed by $F/J$, since $\gp p$ is self-normalizing in
$F$. Now if $L$ meets the stabilizers of two distinct cosets,
a common nonidentity element of $L$ fixes both. By the claim the
cosets lie in the same translate. Their intermediate vertex has
stabilizer $L$ by maximal cyclicity. Applying this to every pair
shows that the translates are disjoint and exhaust the graph
with all its incidences. If $D$ is malnormal the graph has only
isolated vertices. This proves the proposition.
\end{proof}

\subsection{A sequence of overgroups}

The subgroup $J$ in Proposition~\ref{turnforest} may itself fail
to be malnormal. Starting with $J_0=D$, repeat the proposition,
replacing the extra generator by $p$ in (i) and by $b$ in (ii).
This gives a finite sequence
\[
                      D=J_0<J_1<\cdots<J_k\le F
\]
ending in a malnormal subgroup. Indeed count occurrences of
$X^{\pm1}$ in a reduced word. The count is the same for $S$ and
$Sc$. In (i) write $p=h y h^{-1}$ in reduced form with $y$
cyclically reduced. Since $y$ involves $X$ and $m\ge2$, the count
for $p$ is strictly less than for $h y^m h^{-1}$. In (ii) absorb
the terminal $C$-word of $b$ into the conjugation of $p$ inside
$C$. The count for $b$ is then half that for $Sc$. Strict inclusion
at each step follows from the neighbor lists in the proposition.
For $R$ use $F=B*\gp Y$ and the same construction.

Fix a vertex $v=gF$ of $T$ and identify $G_v$ with $F$ by
conjugation by $g^{-1}$. The outgoing edges $gfD$ are indexed by
$fD\in F/D$ and the incoming edges $gft^{-1}D$ by $fR\in F/R$.
Use the outgoing edges first.
For a coset $b=fJ_i$ of level $i$ put $F_b=fJ_if^{-1}$. For
$i>0$ the \emph{children} of $b$ are the cosets $gJ_{i-1}$
contained in $b$. A class $z$ with $v\in Y_z$ \emph{occurs at}
$b$ if the maximal cyclic subgroup of \eqref{classcell} meets
$F_b$ nontrivially. At level zero this says that the edge $b$
lies in $Y_z$. At the top level a class occurs at most once by
malnormality of $J_k$.

For $i>0$ let $T_b$ be the component of the graph of
Proposition~\ref{turnforest} for $J_{i-1}$ whose cosets are the
children of $b$. Its other vertices are the classes occurring at
two or more children, each joined to all children at which it
occurs. The group $F_b$ acts on this tree. A class occurring at
$b$ may occur at no child, at one child, or at exactly the
neighbors of its class vertex. In the first case each representative
in $F_b$ translates on $T_b$. Indeed fixing a child would give
occurrence there, and fixing a class vertex would give a power
fixing all its neighbors. In the other cases a power fixes the
single child or the entire star, respectively, by taking common
multiples over the finite neighbor list. We use the same conventions
for the incoming edges, with the sequence starting at $R$.

\section{Incidence forests}\label{partition}

We shall group the classes in $\mathcal Z$ into parts so that the
stabilizers of the final parts carry all Baumslag--Solitar subgroups
of $G$. At each successor stage the stabilizer of a new part
will act on a tree whose vertices correspond to old parts and,
in one of the two constructions below, to directed lines in $T$.

\subsection{Two operations on partitions}

At stage zero partition $\mathcal Z$ into singletons. For a
$G$-invariant partition write $Q_z$ for the part containing $z$ and put
\[
                         T_Q=\bigcup_{z\in Q}Y_z
\]
for each part $Q$. These sets will be subtrees of $T$. Two distinct
parts may have intersecting subtrees. In each of the following
operations we form a graph $\Gamma$ and replace the parts in each
connected component by their union.

\smallskip
\noindent\emph{Operation 1.}
Take the parts as vertices and adjoin a vertex for each directed
line $\ell$ contained in at least two of the subtrees $T_Q$.
Join $\ell$ to every $Q$ such that $\ell\subseteq T_Q$.

\smallskip
\noindent\emph{Operation 2.}
Take only the parts as vertices. For each $z\in\mathcal Z$ put
an edge labelled $z$ from $Q_z$ to every other part $Q$ preserved
by some nonidentity element representing $z$. We use this operation
only when Operation~1 leaves the partition unchanged. We keep all
labels and count two parallel edges as a circuit of length two.

\smallskip
Both constructions are equivariant. The action on $\Gamma$ has no
inversions, since it preserves the two types of vertices in the
first operation and the directions of the edges in the second.
In Operation~2 we have $Y_z\cap T_Q\ne\varnothing$ for each edge
as above. Indeed, project a vertex fixed by the given representative
of $z$ onto the invariant subtree $T_Q$. Its projection is fixed
as well. Thus in either operation the union of the subtrees in
each component is connected. At a limit ordinal take the union
of the preceding equivalence relations. The part of each $z$ and
its subtree are then increasing unions.

Apply Operation~1 at the first stage, even if the partition does
not change. Subsequently use Operation~1 whenever it changes the
partition, and otherwise use Operation~2. Stop when neither changes
the partition. This happens at a countable ordinal, since each
strict change identifies a new pair in the countable set $\mathcal Z$.

For a vertex or edge $v$ of $T$, let $\Gamma_v$ consist of the
parts $Q$ with $v\in T_Q$ and the following additional vertices
and edges. In Operation~1 take the line vertices of $\Gamma$ for
which $v\in\ell$, with all their incidences. In Operation~2 take
the edges labelled $z$ from $Q_z$ to $Q$ for which
$v\in Y_z\cap T_Q$. Thus for any
vertex or edge of $\Gamma$ the set of cells $v$ at which it occurs
is a nonempty subtree of $T$.

\begin{lem}\label{forests}
In either operation $\Gamma$ is a forest. For every component
$\Delta$ of $\Gamma$ and every vertex or edge $v$ of $T$, the
intersection $\Delta\cap\Gamma_v$ is empty or connected.
At every stage, if a turn in $T_Q$ belongs to some $Y_z$, then
$z\in Q$ and $z$ is unique. Moreover, for distinct parts $Q,Q'$
the intersection $T_Q\cap T_{Q'}$ contains no turn.
\end{lem}

\begin{proof}
Fix a vertex $v$ of $T$ and consider either the outgoing or the
incoming edges at $v$. Use the sequence $J_0<\cdots<J_k$ for
this choice. We call $fJ_k$ a top coset. For a coset $b=fJ_i$ put
\[
       Q(b)=\{z\in Q:v\in Y_z\text{ and }z\text{ occurs at }b\}.
\]
Say that $Q$ occurs at $b$ if $Q(b)\ne\varnothing$.
For $i>0$ let $L_b(Q)$ be the subgraph of $T_b$ consisting of
the children at which $Q$ occurs, together with the full stars
of the class vertices belonging to $Q$. Distinct parts share
no edge in $T_b$, since the class vertex of an edge determines
the part.

We maintain the following two assertions for every $v$ and both
choices of direction.
\begin{enumerate}
\item[\rm(a)] There is at most one top coset at which $Q$ occurs.
If $Q$ occurs at none and $v\in T_Q$, there is just one $z\in Q$
with $v\in Y_z$.
\item[\rm(b)] If $i>0$ and $Q(b)\ne\varnothing$, then $L_b(Q)$
is connected or empty. In the empty case $Q(b)$ is a singleton.
\end{enumerate}
For singletons these assertions follow from malnormality of $J_k$
and the description of $T_b$.

First observe that (a) and (b) imply both assertions about turns.
The two edges of a turn in $T_Q$ are distinct level zero cosets
at which $Q$ occurs. By (a) they lie in a common top coset, so
$k>0$. Take the least level at which they lie in a common coset
$b$. Their respective children in $b$ are distinct, and the path
joining these children in $T_b$ belongs to $L_b(Q)$ by (b).
No other part can contain the turn, since its subgraph would have
to contain the same nonempty path. If the turn belongs to $Y_z$,
its edges have a common level one coset by
Proposition~\ref{turnforest}. The path there has length two with
middle vertex $z$, whence $z\in Q$ and uniqueness follows.

\smallskip
\noindent\emph{The graphs at a vertex.}
Suppose (a) and (b) hold for the current partition. Inside
$\Gamma_v$ form the graph $\Gamma_b$ for each coset $b=fJ_i$.
Keep the parts occurring at $b$. In Operation~1 keep the line
vertices whose edge at $v$ in the chosen direction is a level
zero coset contained in $b$, together with all their incidences.
In Operation~2 keep an edge labelled $z$ from $Q_z$ to $Q$ if
$z$ occurs at $b$ and $Q(b)\ne\varnothing$. For $i=0$ this gives
precisely $\Gamma_e$ for the edge $e$ indexed by $b$, since
$e\in T_Q$ if and only if $Q(b)\ne\varnothing$.

We claim that $\Gamma_v$ is the disjoint union of the graphs of
the top cosets and isolated part vertices. By (a) the top graphs
are disjoint, and in Operation~1 each line determines its top
coset. Consider an edge of Operation~2 in $\Gamma_v$ with label
$z$ and terminal vertex $Q$. Taking a suitable power, choose
$1\ne h\in G_v$ representing $z$ and preserving $Q$. If $Q$
occurred at no top coset, $h$ would preserve the unique class
of $Q$ at $v$ by (a). This would be $z$, since a nonidentity
elliptic element of $C_y$ represents $y$. But $z\notin Q$.
Thus $h$ preserves the unique top coset at which $Q$ occurs.
Consequently $z$ occurs there as well, proving the claim.

\smallskip
\noindent\emph{Passage from the children to their parent.}
Let $b=fJ_i$ with $i>0$. In Operation~1 every line vertex of
$\Gamma_b$, with its incidences, belongs to exactly one child
graph. Consider an edge of Operation~2 in $\Gamma_b$ from $Q_z$
to $Q$ labelled $z$. There is a nonidentity element $h\in F_b$
representing $z$ and preserving $Q$, by taking a common power.
If $L_b(Q)$ were empty, $h$ would preserve the unique member of
$Q(b)$ by (b), again giving $z\in Q$. Thus $L_b(Q)$ is a nonempty
$h$-invariant subtree of $T_b$.

Suppose $z$ occurs at some child. A power of $h$ fixes this child
and hence its projection onto $L_b(Q)$. If the projection were a
class vertex, its class would be $z$, which is impossible. The
projection is therefore a child at which both $z$ and $Q$ occur.
There is only one such child, since the path joining two of them
in $L_b(Q)$ would pass through the class vertex $z$. Hence our
edge belongs to exactly one child graph.

If $z$ occurs at no child, $h$ translates on $T_b$. Its axis lies
in $L_b(Q)$. Any two representatives of $z$ in $F_b$ have
nonzero powers which coincide, so they have the same axis.
This determines $Q$ uniquely, since distinct parts share no edge in
$T_b$. Also $L_b(Q_z)$ is empty, for otherwise it too would contain
the axis. Thus $Q_z(b)=\{z\}$ by (b). The empty case considered
above excludes any edge ending at $Q_z$ in $\Gamma_b$. The edge
under consideration is therefore a leaf edge at $Q_z$.

It remains to identify the copies of a part in different child
graphs. Form the bipartite graph of children $c$ of $b$ and parts
$Q$ occurring at children, with edges given by $Q(c)\ne\varnothing$.
This graph is a forest. Indeed, a simple circuit would give a
closed walk in $T_b$ by joining successive children along the paths
in the corresponding $L_b(Q)$. These paths are nonempty and have
pairwise disjoint edge sets, which is impossible in a tree.

Split each child vertex $c$ of this bipartite forest into the
components of $\Gamma_c$, attaching each $Q$ to the component
containing it. Splitting vertices preserves acyclicity, and
different copies of the same child lie in distinct components.
Indeed a path joining two such copies would give a nonempty
closed walk without repeated edges in the original forest. Replace
each split vertex by its component and identify each incident
part with its copy in that component. Since the pattern of these
identifications is a forest, every simple circuit lies in a single
child graph, and two distinct components of one child graph
remain distinct. Indeed a path leaving one component and returning
to it would have to return through the same attaching vertex.
The isolated vertices and the leaf edges described above leave
both conclusions unchanged.

\smallskip
\noindent\emph{Passage to the whole tree.}
Going up the levels to the top now shows that every simple circuit
in $\Gamma_v$ lies in $\Gamma_e$ for some incident edge $e$
in the chosen direction. Also, for each such $e$, vertices of
$\Gamma_e$ connected in $\Gamma_v$ are connected in $\Gamma_e$.
These conclusions hold in both directions. If there were a simple
circuit in $\Gamma_v$, choose an outgoing edge whose graph contains
it. At the other endpoint repeat the argument with outgoing edges.
Continuing also backwards from $v$ with incoming edges gives a
directed line $\ell$ such that the circuit lies in $\Gamma_e$
for every $e\subset\ell$. In Operation~1 every line vertex of
the circuit would then equal $\ell$, whereas the circuit has at
least two distinct line vertices. In Operation~2 the subtrees of
both endpoints of any edge of the circuit would contain $\ell$,
contrary to the rule for applying that operation. Thus $\Gamma_v$
is a forest.

Glue these vertex forests along the edge graphs over $T$.
Gluing two forests along a common subforest whose distinct
components lie in distinct components on each side again gives
a forest, and distinct components on either side remain distinct.
Indeed each pair of components being glued meets along just one
connected subtree. This applies inductively over finite subtrees
of $T$. More explicitly, on adjoining a leaf $w$ at $v$ the
intersection of $\Gamma_w$ with the previous union is precisely
$\Gamma_{vw}$, by connectedness of the support of each vertex
and edge of $\Gamma$. Distinct components of $\Gamma_{vw}$ lie
in distinct components of $\Gamma_w$ and also of $\Gamma_v$,
hence, by induction, of the previous union. Taking the union over
all finite subtrees gives $\Gamma$. Since any two
connected vertices are joined by a finite path, distinct components
of each $\Gamma_v$ and also of each $\Gamma_b$ remain distinct in
$\Gamma$.

\smallskip
\noindent\emph{The new partition.}
Fix $b$ of positive level and a new part occurring at $b$.
The old parts in it that occur at $b$ are connected in
$\Gamma_b$, allowing the intervening line vertices
in Operation~1. In that operation parts adjacent to the same
line occur at a common child. In Operation~2 the endpoints of
each edge occur at a common child except for the leaf edges,
whose initial vertices contribute empty subgraphs of $T_b$.
Thus the union of the nonempty $L_b(Q)$ is connected if there
are any. If all are empty, there is just one isolated old part
at $b$, and (b) holds for it. The decomposition of $\Gamma_v$
into the top graphs and isolated vertices gives (a) in the same
way. At a limit ordinal (a) and (b) follow by increasing unions.
This completes the induction.
\end{proof}

\section{Stabilizers of the parts}

The component $\Delta$ giving a new part $Q$ at a successor stage
is a tree by Lemma~\ref{forests}. Its stabilizer is $\Stab_G(Q)$.
For every vertex or edge of $\Delta$ its stabilizer in $G$
preserves $\Delta$, so it is also its stabilizer in $\Stab_G(Q)$.
In particular the part vertices have their old stabilizers and
the line vertices have stabilizers $L_\ell$.

\begin{lem}\label{carriers}
The stabilizers of the final parts form a malnormal family
carrying all Baumslag--Solitar subgroups of $G$. In particular
each $P\in\M(G)$ is contained in the stabilizer of a final part.
\end{lem}

\begin{proof}
Each part containing $z$ is preserved by $C_z$, so has nontrivial
stabilizer. If a nonidentity elliptic element preserves a final
part, its class belongs to that part by Operation~2. Thus it
preserves only one final part. A translation preserving two
distinct final parts would have its axis in both subtrees. By
Lemma~\ref{forests} the axis would have no turn and hence would
be directed. This contradicts termination of Operation~1.
Consequently the stabilizers of distinct final parts intersect
trivially. By equivariance they form a conjugation-invariant
family of malnormal subgroups.

Consider a subgroup
$B_0\cong\gp{u,s\mid su^m s^{-1}=u^n}$, where $mn\ne0$,
and denote the corresponding generators by $u,s$. If $u$ is
elliptic, $B_0$ preserves its class and hence the part containing
it. Otherwise $B_0$ preserves the axis of $u$, since the axes
of $u^m$ and $u^n$ coincide. The action of $B_0$ on this axis
has nontrivial kernel. Indeed every torsion-free subgroup of the
isometry group of a simplicial line is cyclic. But $B_0$ is
torsion-free and maps onto $\Z$ by $s\mapsto 1$, $u\mapsto 0$
with nontrivial kernel, so it is noncyclic. Take a nonidentity element of the
kernel and let $z$ be its class. The axis lies in $Y_z$ and hence
in $T_{Q_z}$. As seen above, no two final subtrees can contain a
common line. Therefore all of $B_0$ preserves $Q_z$. The last
assertion now follows from the defining minimality of $\M(G)$.
\end{proof}

After the first operation we shall obtain splittings over cyclic
groups by collapsing certain edges at line vertices. For this we
need to know which incident part can be preserved by a nontrivial
element of the pointwise stabilizer of the line.

\begin{lem}\label{linekernel}
At any stage let $\ell\subseteq T_Q$ be a directed line. If
$1\ne h\in K_\ell$ preserves $Q$, the class of $h$ belongs to $Q$.
\end{lem}

\begin{proof}
Let $z$ be the class of $h$. For a singleton $Q=\{y\}$ we have $h\in C_y$,
so $z=y$. Suppose inductively that the assertion holds at all
earlier stages and that $z\notin Q$.

We first find an earlier $h$-invariant part $Q'\subseteq Q$.
At a successor stage let $\Delta$ be the component giving $Q$.
For each edge $e$ of $\ell$ the graph $\Delta\cap\Gamma_e$
is nonempty, connected by Lemma~\ref{forests}, and invariant
under $h$. If $h$ translates on $\Delta$, its axis belongs to
every such graph. In Operation~1 every line vertex of the axis
would have to equal $\ell$, which is impossible. In Operation~2
each edge of the axis would have a label $y$ with
$\ell\subseteq Y_y$. Since $\ell\subseteq Y_z$ and Operation~1
left the preceding partition unchanged, $y$ and $z$ would belong
to the same old part. But the old part of $y$ lies in $Q$.

Hence $h$ fixes a vertex of $\Delta$. If it fixes a line vertex
$\lambda$, it fixes $\lambda$ pointwise, since $h$ is elliptic
in $T$ and preserves the direction of $\lambda$. Then
$\lambda\subseteq Y_z$, making the old part of $z$ incident
to $\lambda$, again a contradiction. Thus $h$ preserves an old
part $Q'\subseteq Q$. At a limit stage choose $y\in Q$. Since
$y$ and $hy$ lie together in some earlier part $Q'\subseteq Q$,
equivariance gives $hQ'=Q'$.

Follow the parts containing $Q'$ from that earlier stage to the
present one. All are $h$-invariant and none contains $z$. At each
successor the preceding part is the unique fixed vertex of $h$
in the corresponding component tree. Indeed, a fixed edge in
Operation~1 would give a fixed line vertex, already excluded by
the argument above. A fixed edge in Operation~2 would have a
label $y$ with $h\in C_y$, giving $z=y$ in the new part.

Now if an edge $e$ of $T$ fixed by $h$ lies in the new subtree,
the graph over $e$ in this component tree is nonempty, connected
and invariant. Projecting the unique fixed vertex to it shows
that it contains that vertex. Thus $e$ already lay in the
preceding subtree. Since at limits we take increasing unions,
the set of $h$-fixed edges in these subtrees has remained
unchanged since $Q'$. In particular $\ell\subseteq T_{Q'}$,
contradicting the induction hypothesis.
\end{proof}

\begin{prop}\label{edges}
All edge stabilizers in Operation~2 are cyclic. In every
application of Operation~1 after the first, one can collapse
a $G$-invariant forest of edges so that the remaining edge
stabilizers are cyclic. Each nontrivial collapsed component has
the stabilizer of its unique part vertex. We allow the trivial
group as a cyclic group.
\end{prop}

\begin{proof}
In Operation~2 the edge labelled $z$ from $Q_z$ to $Q$ has
stabilizer $C_z\cap\Stab_G(Q)$. It preserves the nonempty
intersection $Y_z\cap T_Q$. This intersection has no turn
by Lemma~\ref{forests} and contains no directed line by the
order of the operations. Thus it is a vertex, a finite segment
or a ray. Its stabilizer fixes a vertex, since the action
has no inversions. Hence the edge stabilizer is cyclic
by \eqref{classcell}.

For a directed line $\ell$ with $K_\ell\ne1$ the classes of
all nonidentity elements of $K_\ell$ lie in one part after
the first operation, since all their subtrees contain $\ell$.
Write $Q(\ell)$ for the part containing these classes at the
current stage. The group $L_\ell$ normalizes $K_\ell$ and
therefore preserves $Q(\ell)$. Also $\ell\subseteq T_{Q(\ell)}$.
Whenever such an $\ell$ is a line vertex in a subsequent
application of Operation~1,
collapse its edge to $Q(\ell)$. The edges so chosen form a
$G$-invariant union of disjoint stars, each with a unique part
vertex as center. The stabilizer of the star is precisely that
of its center.

Every other edge at $\ell$ has stabilizer intersecting $K_\ell$
trivially by Lemma~\ref{linekernel}. Thus its stabilizer embeds
in the translation group of $\ell$. This also holds for all
edges at $\ell$ if $K_\ell=1$. Each uncollapsed edge corresponds to a unique edge of the
quotient tree. By equivariance its stabilizer is unchanged.
\end{proof}

\section{Derivations and free kernels}\label{affine}

Suppose $P\in\M(G)$ and $\ell$ is a directed line. The pointwise
stabilizer $P\cap K_\ell$ is free, since it lies in a conjugate
of $F$. To apply Lemma~\ref{freecyc} at a line vertex we need
this free group to have finite rank. We prove finiteness for the
line vertices that occur in the splittings of $P$ by considering
derivations on $P$ and on the successive vertex groups.

The torsion-free one-relator group $G$ of \eqref{G} is locally
indicable by the theorem of Brodski\u{\i} \cite{Howie}. By
\cite[Corollary~1.4]{JZLA} we can fix a division ring $\mathbb K$
containing $\Q G$. For $H\le G$ a \emph{derivation} is a map
$f\colon H\to\mathbb K$ such that
\[
                 f(uv)=f(u)+u f(v)\qquad(u,v\in H).
\]
It is \emph{inner} if $f(u)=(1-u)c$ for all $u\in H$ and some
$c\in\mathbb K$. The derivation identity says that the maps
$\mathbb K\to\mathbb K$, $z\mapsto uz+f(u)$, define an action of $H$ on $\mathbb K$.
Innerness says that this action has a common fixed point.
Each $u\ne1$ fixes exactly one point, since $1-u$ is invertible.

\begin{lem}\label{affineP}
For $P\in\M(G)$ every derivation $P\to\mathbb K$ is inner.
\end{lem}
\begin{proof}
We recall the argument of \cite[proof of Lemma~11.2]{Rel}. In the action
associated with a derivation, write $P_a$ for the stabilizer
of $a\in\mathbb K$. The nontrivial $P_a$ form a malnormal
family in $P$. Indeed $gP_ag^{-1}=P_{g\cdot a}$ for $g\in P$,
and a nontrivial intersection forces equality of the points.
If $su^ms^{-1}=u^n$ in $P$, with $u\ne1$ and $mn\ne0$, then
$u,u^m,u^n$ have the same unique fixed point. Hence $s$ fixes
it as well. Thus the family carries all Baumslag--Solitar
subgroups of $P$.

In $\M(G)$ replace the conjugates of $P$ by all $G$-conjugates
of the nontrivial $P_a$. This family still carries all
Baumslag--Solitar subgroups of $G$. To check malnormality,
a nontrivial intersection of $gP_ag^{-1}$ with a member of
$\M(G)$ forces the latter to be $gPg^{-1}$. In particular, if
$gP_ag^{-1}$ meets $hP_bh^{-1}$ nontrivially, then $h^{-1}g\in P$
by malnormality of $P$. After conjugating by $h^{-1}$ the
assertion follows inside $P$. By minimality of $\M(G)$ some
member of the new family contains $P$. It must be $gP_ag^{-1}$
with $g\in P$, so $P$ fixes $g\cdot a$.
\end{proof}

\begin{lem}\label{affineTree}
Let $H\le G$ be finitely generated, and suppose every derivation
$H\to\mathbb K$ is inner. Suppose $H$ acts without inversions on
a tree with finite quotient and each edge stabilizer is trivial,
infinite cyclic, free abelian of rank two or a Klein bottle group.
Then each vertex stabilizer $V$ is finitely generated and every
derivation $V\to\mathbb K$ is inner.
\end{lem}
\begin{proof}
Choose a spanning tree in the quotient and a lift starting at the
given vertex. Write a finite generating set of $H$ as closed paths
based there, with vertex group labels. At each vertex retain the
subgroup generated by the finitely many labels used there and by
generators of all incident edge images. In reducing a product of
the paths and their inverses, each cancellation of an edge and
its inverse transfers an element of one edge image to the other.
Thus all vertex labels remain in the retained subgroups. A word
representing an element of $V$ reduces to a path of length zero
by the normal form theorem. Hence the retained subgroup at the
base vertex is $V$.

Start with the affine action of $V$ given by any derivation.
Every restriction to an edge group has a fixed point, by the
unique fixed point property for a generator in the cyclic case
and the relation $sbs^{-1}=b^{\pm1}$ in the two noncyclic cases.
Extend the action along the spanning tree. At each new vertex
choose the inner derivation fixing the point already fixed by
the joining edge group, choosing any point for a trivial group.
The two actions on this edge agree since their linear parts agree.

For a stable letter $s$ outside the spanning tree, write
$sUs^{-1}=W$ for the relation on its two edge images. Choose
fixed points $a,b$ for the actions of $U,W$, respectively, and
let $s$ act by the map $\mathbb K\to\mathbb K$ given by
\[
                       z\longmapsto sz+(b-sa).
\]
This map takes $a$ to $b$. Conjugating the action of $u\in U$
by it gives an affine map fixing $b$ with linear part left
multiplication by $sus^{-1}$. Thus all the defining relations
hold. The resulting action gives a derivation of $H$ extending
the given one. Its common fixed point is fixed by $V$.
\end{proof}

\begin{lem}\label{affineKernel}
Let $H\le G$ be finitely generated, and suppose every derivation
$H\to\mathbb K$ is inner. If $H=K\rtimes\gp s$, where $K$ is
free and $s$ has infinite order, then $K$ has finite rank.
\end{lem}
\begin{proof}
Let $\phi\colon K\to K$ be conjugation by $s$. Multiplying each
member of a finite generating set of $H$ by a suitable power of
$s$ gives a finite subset $S\subseteq K$ such that $S$ and $s$
generate $H$. For $n\ge0$ put
\[
      A_n=\gp{\phi^i(S)\mid 0\le i\le n},\qquad r_n=\rk A_n .
\]
These groups are free of finite rank. For $n\ge1$ form the HNN
extension
\[
      H_n=\gp{A_n,\tau\mid \tau a\tau^{-1}=\phi(a),\ a\in A_{n-1}}.
\]
The inclusions $A_n\le A_{n+1}\le H$ induce epimorphisms $H_n\to H_{n+1}$
and $\pi_n\colon H_n\to H$ sending $\tau$ to $\tau$ and to $s$,
respectively. Indeed $\tau^i x \tau^{-i}=\phi^i(x)$ for $x\in S$
and $0\le i\le n$, so $S$ and $\tau$ generate $H_n$.

Every word in $S,\tau$ trivial in $H$ is trivial in all sufficiently
late $H_n$. Its total $\tau$-exponent is zero. Conjugate it by a
power of $\tau$ so that the partial $\tau$-exponents at occurrences
of letters of $S^{\pm1}$ are nonnegative. Take $n$ larger than
all these exponents. Replacing each letter $x\in S^{\pm1}$ at
partial exponent $i$ by $\phi^i(x)$ and deleting the letters
$\tau^{\pm1}$ now gives a word in $A_n$ representing the conjugated
word in both groups. Since $A_n$ embeds in $H$, the claim follows.

On $\mathbb K$ let $H_n$ act linearly through $\pi_n$, so that
the derivation identity reads
$f(uv)=f(u)+\pi_n(u)f(v)$. Evaluation on $S,\tau$ identifies the
derivations of $H_n$ with a right $\mathbb K$-subspace $D_n$ of
$\mathbb K^{|S|+1}$. The epimorphisms give $D_{n+1}\subseteq D_n$.
Their intersection consists precisely of the derivations of $H$,
evaluated on $S,s$. Indeed the value of a derivation on a word
is determined by the tuple and the fixed linear action, and
every relation of $H$ holds in some $H_n$. This intersection
has dimension one, since all derivations of $H$ are inner and
$1-s$ is invertible. The descending chain stabilizes, whence
$\dim_{\mathbb K}D_n=1$ for all sufficiently large $n$.

Choosing bases of $A_n$ and $A_{n-1}$ gives a presentation of
$H_n$ on $r_n+1$ generators with $r_{n-1}$ relators. Arbitrary
derivation values on these generators give an affine action of
the free group with the prescribed linear parts. It descends to
$H_n$ precisely when the values on the relators vanish, giving
$r_{n-1}$ right $\mathbb K$-linear equations. Consequently
\[
                1+r_n-r_{n-1}\le\dim_{\mathbb K}D_n=1
                     \qquad\text{for all large } n .
\]
Thus the ranks $r_n$ are bounded. Collecting powers of $s$ on
the right in any word representing an element of $K$ shows that
the $\phi^i(S)$ for $i\in\Z$ generate $K$. Hence we have the
increasing union
\[
                         K=\bigcup_{n\ge0}\phi^{-n}(A_{2n}).
\]
Every finite subset of $H_1(K,\Q)$ lies in the image of
$H_1(\phi^{-n}(A_{2n}),\Q)$ for some $n$, by choosing finitely
many representatives in the union. No injectivity on homology
is required.
Its span therefore has dimension at most $\sup_n r_n$. Since
$K$ is free, its rank is bounded by this same number.
\end{proof}

\section{The peripheral subgroups of the two-word groups}\label{application}

\begin{prop}\label{peripherals}
For $G$ as in \eqref{G}, every finitely generated $P\in\M(G)$
belongs to $\D$.
\end{prop}
\begin{proof}
Fix $P$. For each part $Q$ at any stage of the construction in
Section~\ref{partition} put
\[
                         H_Q=P\cap\Stab_G(Q).
\]
We prove by induction on the stage that $H_Q$ belongs to $\D$
whenever it is finitely generated and all its derivations into
$\mathbb K$ are inner. We shall use repeatedly that a finitely
generated group acting on a tree preserves a nonempty subtree
with finite quotient. Take the translates of a vertex and of
the paths from it to its images by finitely many generators.
Their union is connected since the generators and their inverses
give paths to every translate.

\smallskip
\noindent\emph{Class and line stabilizers.}
At stage zero $Q=\{z\}$ and $A=H_Q=P\cap C_z$ acts on $Y_z$.
If $A$ contains a nonidentity elliptic element, this element
represents $z$. A nonzero power of it therefore fixes any
prescribed cell of $Y_z$. By \eqref{classcell} all cell
stabilizers in $A$ are therefore infinite cyclic.
Restrict to an $A$-invariant subtree $T_A\subseteq Y_z$ with
finite quotient. This exhibits $A$ as a generalized
Baumslag--Solitar group. If there is no such element, the
action is free and $A$ is free of finite rank. Both groups
belong to $\D$.

For later use suppose $L=P\cap L_\ell$ satisfies the same two
hypotheses as $H_Q$. The pointwise stabilizer $K=P\cap K_\ell$
is free and the signed displacement on $\ell$ is given by
$\chi|_L$.
If $L=K$, it is free of finite rank. Otherwise a lift $t_\ell$
of the least positive displacement gives $L=K\rtimes\gp{t_\ell}$.
Lemma~\ref{affineKernel} gives finite rank of $K$, so again
$L\in\D$.

\smallskip
\noindent\emph{Successor stages.}
Let $Q$ be obtained from a component of the forest of
Lemma~\ref{forests}. Use this component as a tree at the first
stage. At later stages make the collapses of Proposition~\ref{edges}
when applicable. The action of $H_Q$ on the resulting tree has
no inversions. Restrict it to a nonempty invariant subtree with
finite quotient. At any lift of a vertex its stabilizer in $H_Q$
is the full intersection of $P$ with the stabilizer of the
corresponding old part or line. Indeed preserving this object
preserves its component, and a collapsed star has the stabilizer
of its center.

At the first stage an edge joins $z$ to $\ell\subseteq Y_z$,
and its stabilizer is
\[
                       E=P\cap C_z\cap L_\ell .
\]
Its kernel on $\ell$ is cyclic since it fixes a vertex of $Y_z$
and lies in $C_z$. Its image consists of translations. If either
kernel or image is trivial, $E$ is cyclic. Otherwise choose a
generator $b$ of the kernel and a lift $s$ of the least positive
displacement in the image. The extension splits, giving
\[
       E=\gp{b,s\mid sbs^{-1}=b^\epsilon},\qquad
       \epsilon=\pm1,\qquad \chi(b)=0,\quad \chi(s)>0 .
\]
At later stages all edge groups are cyclic by
Proposition~\ref{edges}. In all cases Lemma~\ref{affineTree}
gives both induction hypotheses for every vertex stabilizer.
Thus the vertex groups belong to $\D$ by the induction hypothesis
and the line calculation above. At every successor stage after
the first, the defining closure of $\D$ now gives $H_Q\in\D$.

\smallskip
\noindent\emph{Noncyclic edges at the first stage.}
In the finite quotient graph of groups cut all edges with
trivial or infinite cyclic group. Consider a remaining connected
component with an edge. It is bipartite, with vertex groups
$A=P\cap C_z$ and $L=P\cap L_\ell$ in coordinates at lifts.
Use the restrictions of $\chi$ for the vertex heights. They
agree on both images of every edge group since changes of lifts
act by conjugation. We verify the conditions of
Section~\ref{block}.

At the class vertex $b$ is a nonidentity elliptic element of
$A$, so the internal tree $T_A$ above has infinite cyclic cell
stabilizers. They have height zero since they lie in conjugates
of $F$. The tree contains $\ell$, the axis of
$s$, since every nonempty $s$-invariant subtree contains this
axis. The group $E$ is exactly $\Stab_A(\ell)$. At the line
vertex $L$ contains the translation $s$ and has the splitting
given above. Since $b$ represents $z$,
\[
               \Cm_L(\gp b)=L\cap C_z=E,\qquad
               E\cap K=\gp b .
\]
Every root of $b$ in $K$ belongs to its commensurator and hence
to $\gp b$. Thus $b$ is indivisible in $K$.

At a fixed lift of a class vertex, incident edges correspond
injectively and $A$-equivariantly to their lines. At a lift of
a line vertex they correspond injectively and $L$-equivariantly
to their classes $z$. Conjugate cyclic subgroups $\gp b$ at
this vertex would give classes in the same $L$-orbit. Since
incidences in the quotient are exactly the orbits of edges
at the lift under its stabilizer, both orbit conditions follow.
This proves that each such component has fundamental group in
$\D$. Isolated vertices have already been treated. Restoring
the cut edges gives a finite graph of these groups with trivial
or infinite cyclic edge groups, by taking a spanning tree in
each component and extending their union to one in the whole
graph. Hence $H_Q\in\D$ at the first stage as well.

\smallskip
\noindent\emph{Limit stages.}
Choose $z\in Q$. The class $z$ and its translates by a finite
generating set of $H_Q$ already lie together in a part $Q'$ at
one earlier stage. By equivariance each generator preserves
$Q'$, so $H_Q\le H_{Q'}$. Conversely every element preserving
$Q'$ preserves the later part containing it. Hence $H_Q=H_{Q'}$,
and induction applies.

Finally Lemma~\ref{carriers} and minimality of $\M(G)$ give a
final part $Q$ with $P\le\Stab_G(Q)$. Now $H_Q=P$ is finitely
generated by hypothesis and all its derivations are inner by
Lemma~\ref{affineP}. This proves the proposition.
\end{proof}

\begin{proof}[Proof of Theorem~\ref{twoword} for a fixed presentation]
By \cite[Theorem~A]{Rel} the group $G$ is hyperbolic relative
to finitely many representatives of the conjugacy classes in
$\M(G)$, all finitely generated. By Proposition~\ref{peripherals}
we may fix a description in $\D$ of each representative, with
the images of its generators given as words in $G$. These are
finite data for the fixed group. A word known to lie in a
representative can be rewritten in its generators by enumeration
and the word problem in $G$, which follows from the HNN normal
form and subgroup membership in the free base.

Theorem~\ref{class} gives the rules \eqref{rules} within each
representative. Apply the relative conjugacy argument
of Lemma~\ref{relative}, using disjoint auxiliary indices for the
different representatives. For the empty family only the
loxodromic calculation is needed. If $G$ itself is peripheral,
Theorem~\ref{class} applies directly. This proves the assertion
for every input list in the fixed group $G$.
\end{proof}

\section{The uniform conjugacy problem}\label{uniform}

Two different relative structures occur. Theorem~A of \cite{Rel} guarantees
a successful search for the peripheral groups needed in Theorem~\ref{twoword}.
Theorem~4.1 of \cite{Rel} concerns a different calculation in the base of a
Magnus splitting. For a Magnus subgroup $U$ of the base $H$ we need a
relative quasiconvexity bound. When the $w$-subgroup $P$ occurs,
we also need to compute $P\cap s^{-1}Ut$ for given $s,t\in H$,
including a decision of emptiness. We give the two searches separately.

\subsection{Finding the peripheral descriptions in Theorem~\ref{twoword}}\label{uniformC}
For a two-word group of the form \eqref{G}, Theorem~A of \cite{Rel} and Proposition~\ref{peripherals}
give a finite peripheral family whose members have descriptions in the
class $\D$ of Section~11.1. We use Proposition~\ref{peripherals}
only for existence. We need neither the final partition of
Section~\ref{partition} nor a bound on the ranks in
Lemma~\ref{affineKernel}. By Lemma~\ref{relative} any relatively
hyperbolic structure in which we can compute the peripheral power
rules suffices. In particular, we need not recognize $\M(G)$.

\begin{lem}\label{enumD}
The valid descriptions of $\D$ in Section~11.1, together with their finite
presentations, are recursively enumerable.
\end{lem}
\begin{proof}
Enumerate finite construction trees, including bases, inverse automorphisms,
graphs, heights and words for the edge maps. Free group calculations check
the automorphisms. For each subsequent trivial or cyclic edge, nontriviality
of the required images is decidable by the word algorithms at the preceding
stage. All vertex groups are torsion-free. It remains to check the incidence
conditions of Section~\ref{block} before applying Proposition~\ref{bip}. Check the height
equations, including the vanishing of height on the cyclic vertex
groups of $A$ and on $K$ in $L=K\rtimes\gp t$, and check $\eta(t)>0$.
Check $b\ne1$, $\eta(b)=0$, $\eta(s)>0$ and $sbs^{-1}=b^{\pm1}$
at both ends with the prescribed sign. These checks imply injectivity on the
edge group by the normal form $b^i s^j$.

At $L$ check that $b$ is indivisible in $K$. Compute
generators of $\Cm_L(\gp b)$ by Lemma~\ref{freecyc} and check
that each belongs to $\gp{b,s}$. Height determines $j$ and the remaining
test is cyclic membership. The reverse inclusion follows from the relation.
For distinct incidences, conjugacy of their cyclic groups reduces to
conjugacy of generators up to sign, decidable by Lemma~\ref{freecyc}.

At the generalized Baumslag--Solitar vertex $A$, check ellipticity of $b$.
The translation axis $\ell$ of $s$ is fixed pointwise by $b$, since $b$
commutes with $s^2$ and is elliptic. Apply the finite axis comparison in
Lemma~\ref{check} to the different incidences and also to $\ell$ itself. We explain how to verify
$\Stab_A(\ell)=\gp{b,s}$. Fix $v\in\ell$.
Modulo left multiplication by $\gp s$, an element preserving $\ell$
takes $v$ into one fundamental interval. For each possible target $z$
choose a transporter $g$ if one exists. Write $A_z=\gp c$ and
$b=c^q$, $q\ne0$. All transporters are $c^i g$ and it suffices to take
$i$ modulo $|q|$, since $b$ fixes $\ell$. The equality test for the
two axes in Lemma~\ref{check} uses only the cyclic vertex stabilizers and the
relation with $b$. Check that every successful transporter belongs to
$\gp{b,s}$ using height and cyclic membership in $A$ (Proposition~\ref{cyclic}).
This checks the required equality. Starting with a vertex on
another incident axis gives the test for equality of the two axis orbits.
\end{proof}

\smallskip\noindent\emph{Completion of the proof of Theorem~\ref{twoword}.}
We first specify how we compare two finite presentations.
For groups $B_1,B_2$ given by such presentations enumerate pairs
of assignments of words to generators, one in each direction.
Require proofs that the images of the defining relators are trivial
and that both composites fix the generators. Such proofs are finite
expressions as products of conjugates of relators and their inverses
in the corresponding free groups. On success we have mutually
inverse isomorphisms $B_1\to B_2$ and $B_2\to B_1$, given on
generators. Every isomorphism together with its inverse admits
such a finite verification.

Run the following searches in parallel.
\begin{enumerate}
\item[\rm(i)] Compare the presentation \eqref{G} with every
presentation obtained in Lemma~\ref{enumD}.
\item[\rm(ii)] Enumerate all finite tuples $(S_1,\ldots,S_k)$
of finite sets of words in the generators of $G$, allowing $k=0$.
Omit trivial subgroups, using the word problem. For each tuple
apply \cite[Theorem~2]{DG} to $G$ and the subgroups
$P_i=\gp{S_i}$. This procedure terminates precisely in the
relatively hyperbolic case. It decides whether all $P_i$ are proper,
gives a linear isoperimetric constant and gives presentations of
the $P_i$ on the given generating sets $S_i$
\cite[Corollary~3.3 and the proof of Corollary~3.5]{DG}.
Discard improper structures. For each remaining tuple compare each of the returned
presentations with those in Lemma~\ref{enumD}. Accept the tuple
when a comparison has succeeded for every $P_i$ in this tuple.
\end{enumerate}
Interleave all the computations, including the comparisons in
both searches, so that each receives arbitrarily many steps if
no answer has yet been found. This is the search of
\cite[Theorem~3]{DG} with the changes of generators retained.
If $\M(G)=\{G\}$, (i) succeeds by Proposition~\ref{peripherals}.
Otherwise \cite[Theorem~A]{Rel} and Proposition~\ref{peripherals}
give a tuple for which (ii) succeeds.

Stop at the first success. In (i) use Theorem~\ref{class} directly.
In (ii) a word known to belong to $P_i$ can be rewritten on $S_i$
by enumeration and the word problem in $G$. Use the computed
isomorphisms and Theorem~\ref{class} for the peripheral lists.
Apply Lemma~\ref{relative} with the constants computed below.
For $k=0$ only its loxodromic calculation is needed. This proves
Theorem~\ref{twoword} independently of the induction in
Section~\ref{deduction}.

\subsection{Computing the data for Magnus subgroups}\label{magdata}
In the torsion-free one-relator base $H$ use the structure of Section~3.1.
Let $w$ be the cyclically reduced relator in the given free basis.
If $w=1$, take the empty peripheral family. For $w\ne1$ the
torsion theorem excludes proper powers. Enumerate the finitely
many based folded quotient graphs of rank two of the circuit
labelled by $w$. Choose a basis by a maximal tree in each graph.
Retain precisely the graphs in which Whitehead's algorithm shows
that $w$ is nonprimitive. This list represents every rank-two
subgroup in which $w$ is nonprimitive.
Indeed the image of the lift of $w$ carries a free factor of the based
core, and a proper factor would be cyclic, making $w$ primitive there
or a proper power. Thus the lift fills the core. If the list is nonempty,
find the unique maximal candidate by inclusion tests using folding
\cite[Lemma~6.4, Theorem~6.17 and Proposition~6.19]{LW}. Its basis gives the generators of the $w$-subgroup $P$.
If the list is empty, use the empty peripheral family.

When the list is nonempty we have $\pi(w)=2$. Then $P=H$ for
a two-generator presentation and $P$ is proper in higher rank
by abelianization.
When $P=H$ the Magnus subgroups are cyclic or trivial by \cite[Theorem~4.1]{Rel}. Lemma~\ref{double} then uses the mixed equation directly, and
the nontrivial cyclic generators suffice for Lemma~\ref{lox}.
In the remaining cases $\mathcal P$ is empty or consists of
one proper subgroup $P$.

\smallskip\noindent
\emph{The relative presentation.}
The next calculations apply also to the proper peripheral families
in Section~\ref{uniformC}. Include the peripheral generators in
the ordinary generating set before triangulating the presentation,
keeping the changes of generators. Write $X$ for the resulting
finite symmetric generating set, $d_X$ for the ordinary metric
and $d$ for the relative metric. Keep the ordinary and peripheral
alphabets disjoint. Each peripheral word problem is solved by
substitution in the ambient group.

Use \cite[Theorem~2]{DG} with this presentation and the given
peripheral generators. Let $C_1\ge1$ be the linear area bound for
the presentation of \cite[Section~1.2]{DG}. Discarding peripheral
multiplication cells leaves the ordinary triangular relators and
the identifications of peripheral generators with ordinary letters.
Thus in Section~3.2 we can take $M_0\le3$, and the letters of
$\Omega_P$ have ordinary length one. By \cite[Lemma~2.27]{Os}
we can take $C_0=3C_1$ in the isolated component estimate.
This makes both searches of Section~3.2 finite and effective.
For the empty family use the ordinary presentation.

\smallskip\noindent
\emph{Metric bounds.}
We give the details since the constants must be found without
any quasiconvexity bound for the Magnus subgroups. By
\cite[Theorem~2.4]{Ca} we can compute a hyperbolicity constant
of the relative graph. For vertices use the Gromov product
\[
 (x\mid y)_o=\tfrac12\bigl(d(o,x)+d(o,y)-d(x,y)\bigr)
\]
and take an integer $\delta\ge1$ such that
$(x\mid z)_o\ge\min\{(x\mid y)_o,(y\mid z)_o\}-\delta$.
For example, if $\delta_0$ is an integer bound for vertex slimness
of triangles in $d$, take $\delta=4(\delta_0+1)$. Indeed, a vertex
of $[o,y]$ at distance strictly less than
$\min\{(x\mid y)_o,(y\mid z)_o\}-\delta_0$ from $o$ is within
$\delta_0$ of both $[o,x]$ and $[o,z]$, since it cannot be that
close to $[x,y]$ or $[y,z]$. Taking the last such vertex and using
the triangle inequality gives the bound. If there is no such
vertex the product inequality is immediate.

The triangle thinness constant in the comparison with a tripod
can be taken to be $\xi=4\delta+4$. Indeed, for points at equal
distance $t\le (x\mid y)_o$ on $[o,x]$ and $[o,y]$, two applications
of the product inequality give a product at least $t-2\delta$
when the points are vertices. Rounding $t$ down on both sides
adds at most two to the distance. By
\cite[proof of Theorem~3.26, (3.27)--(3.29), and Corollary~3.33]{Os}
we can therefore use
\[
                         C=\lceil110 C_0\xi^2\rceil
\]
as an \emph{ordinary} distance bound from a vertex on one side of
a relative geodesic triangle or quadrilateral to a vertex on the
other sides. In particular, moving one endpoint of a geodesic by
one ordinary generator costs at most $C+1$ in the ordinary Hausdorff
distance between vertex sets, by the triangle with that edge as
third side.

Here is a direct bound for the comparison needed below. For a
finite edge path $p$ let $\ell(p)$ denote its length and $p_-,p_+$
its endpoints. Suppose that for some integer $Q\ge1$
\begin{equation}\tag{*}\label{comparison}
               \ell(p')\le Q\bigl(d(p'_-,p'_+)+1\bigr)
\end{equation}
for all subpaths $p'$ between vertices of $p$. If $q$ is a relative
geodesic with the same endpoints, then every vertex of $q$ is within
ordinary distance
\[
                     D_Q=9C^2 Q(2C+7)
\]
of a vertex of $p$.

Indeed, let $\rho$ be the maximum, over the vertices of $q$, of
their distance in $d$ to the vertex set of $p$. On either side of
a vertex $v$ of $q$ mark the vertex at distance $\rho+C+1$ from
$v$, or the corresponding endpoint if it is closer. Join the
marked vertices to nearest vertices of $p$ by relative geodesics,
using the common endpoints when a mark is an endpoint. A joining
side of positive length has relative distance greater than $C$
from $v$. The quadrilateral estimate therefore puts $v$ within
ordinary distance $C$ of a vertex on the geodesic joining the
two chosen vertices of $p$. This holds also for a joining side
of length zero, since its vertex is on this last geodesic.

The intervening subpath of $p$, traversed in either direction,
has length at most $Q(4\rho+2C+3)$ by \eqref{comparison}.
Put $n$ equal to its length or to $1$ if that length is zero.
Bisect this subpath at a middle vertex, join it to both endpoints
by geodesics and apply the triangle estimate. Repetition gives
ordinary distance at most $C\lceil\log_2 n\rceil$ from every
vertex of the joining geodesic to this subpath, since a geodesic
across a single edge has no other vertices. Put $A=Q(2C+7)$.
Since $n\le A\max\{1,\rho\}$ and $\lceil\log_2 n\rceil\le2\sqrt n$,
the ordinary distance from $v$ to the vertex set of $p$ is at most
\[
 C(1+\lceil\log_2 n\rceil)\le 3C\sqrt{A\max\{1,\rho\}} .
\]
Since $d\le d_X$, this also bounds $\rho$, giving
$\rho\le 9C^2 A$. Substitution gives the asserted ordinary bound.

For clarity we give a local test with computable global constants.
First, when \eqref{comparison} holds on all vertex subpaths, every
vertex of $p$ is within \emph{relative} distance $R=D_Q+Q(2D_Q+2)$
of $q$. For each vertex of $q$ choose a vertex of $p$ within $D_Q$,
choosing the corresponding ends of $p$ at the ends of $q$.
Consecutive choices are separated along $p$ by at most $Q(2D_Q+2)$
edges. The intervals between them cover $p$. For a constant $q$
use $\ell(p)\le Q$.

Choose an integer $a>2Q(1+2R+2\delta)$ and put $L=2a$.
Suppose \eqref{comparison} holds on all vertex subpaths of
length at most $L$. In any vertex subpath take vertices
$x_0,\ldots,x_m$ at intervals of $a$ edges starting at its initial
vertex and leaving fewer than $a$ edges at the end. Write
$d_i=d(x_{i-1},x_i)$. Then $d_i\ge a/Q-1$ and
\[
                 (x_{i-1}\mid x_{i+1})_{x_i}\le R
                     \quad(1\le i<m),
\]
since $x_i$ lies within $R$ of $[x_{i-1},x_{i+1}]$ by the
preceding estimate. Inductively $(x_0\mid x_{i+1})_{x_i}\le R+\delta$.
Indeed the first case is immediate, and for $i>1$ we have
\[
 (x_0\mid x_{i-1})_{x_i}
      =d_i-(x_0\mid x_i)_{x_{i-1}}>R+\delta .
\]
Apply the product inequality at $x_i$. Each full interval thus
increases the distance from $x_0$ by at least
$a/Q-1-2(R+\delta)>a/(2Q)$. Allowing for the final interval gives
\[
        \ell(p')\le 2Qd(p'_-,p'_+)+(2Q+1)a
\]
on every vertex subpath, including those shorter than $a$.
If endpoints inside edges are allowed, completing at most two
edges shows that an additional $4Q+2$ in the additive constant
suffices.

In Lemma~\ref{track} use $Q=1$ and choose $k$ larger than
$L$ and the sum of the two global constants, including this
allowance. Two vertices of a
$k$-local geodesic in one peripheral coset are then separated
along the path by fewer than $k$ edges, hence by at most one.
For any global estimate $\ell\le\lambda d+c$ on vertex subpaths
the comparison above applies with $Q=\lceil\max\{1,\lambda,c\}\rceil$.
These bounds give the constants in Lemmas~\ref{track},
\ref{relative} and~\ref{double} that depend only on the relative graph.
In particular one can use $C'=C_0$ in Lemma~\ref{double}.

\begin{lem}\label{magnus}
Suppose all peripheral subgroups are proper. Let $U\le H$ be a Magnus
subgroup on the basis $Y$. One can compute
a relative quasiconvexity constant $\kappa_U$, a list of representatives
of the nontrivial $U\cap gPg^{-1}$ up to $U$-conjugacy, and, for any
$s,t\in H$, decide emptiness of
\[
             A(s,t)=P\cap s^{-1}Ut .
\]
If this set is nonempty one obtains a witness and a generator of
$P\cap s^{-1}Us$ (possibly the identity). The assertions involving $P$
are omitted for the empty family.
\end{lem}
\begin{proof}
Theorem~4.1 of \cite{Rel} gives relative quasiconvexity and cyclic or trivial
intersections for the $w$-subgroup. For the empty structure use the ordinary
quasiconvexity cited in Section~3.1. We give the finite test explicitly, following
the local approach of \cite{Ca}. This avoids any assumption about
membership in arbitrary finitely generated subgroups of $P$.

\smallskip\noindent
\emph{Candidate cyclic subgroups.}
For the empty family take the empty list. Otherwise enumerate finite lists, including the empty list, of
\[
 O_i=\gp{z_i}\le U,\qquad g_i\in H,\qquad
 c_i=g_i^{-1}z_i g_i\in P .
\]
Require the $z_i$ to be nontrivial and indivisible in the free group $U$,
and the $O_i$ to be pairwise nonconjugate in $U$. These are effective tests.
Then $O_i=U\cap g_iPg_i^{-1}$ by cyclicity. Conversely every nontrivial
intersection is maximal cyclic in $U$, since malnormality of $P$ implies
root closure. Let $\mathcal O$ denote the disjoint union of the nonidentity
elements of the $O_i$. By \cite[Theorems~9.1 and 10.1]{Hr} there is a finite
list representing all these intersections for which the inclusion
\[
             (U,d_{Y\cup\mathcal O})\longrightarrow (H,d)
             \quad\text{is a quasi-isometric embedding}.
\]
For any proposed list one can test geodesicity in the relative
metric of $U$. For a word of length $l$ form the language of products
of fewer than $l$ basis letters, their inverses or nonzero powers
of the $z_i$. This is a rational language on $Y^{\pm1}$. In a finite
automaton accepting it, add empty transitions across inverse pairs
separated by a path of empty transitions, until no more can be added.
Restrict to freely reduced words. The resulting language consists
precisely of the reduced representatives of the products. A word of
length $l$ in the relative alphabet is geodesic if and only if its
freely reduced representative on $Y$ is absent from this language.

Represent each letter of $Y^{\pm1}$ by a nonempty ordinary word.
Expand a letter $z_i^m$ from $\mathcal O$ as $g_i c_i^m g_i^{-1}$,
using ordinary words on both sides of a single $P$-edge. Choose an integer $M\ge1$
bounding the lengths of the expansions of all letters, including $Y^{\pm1}$.
Every relative geodesic in $U$ expands without two peripheral edges in
the same left $P$-coset. Indeed, for prefixes $x,y\in U$ such a coincidence
would give $xg_iP=yg_jP$. Intersecting the corresponding conjugates of
$P$ with $U$ yields $xO_ix^{-1}=yO_jy^{-1}$. Thus $i=j$ and
$x^{-1}y\in O_i$ by the normalizer property of maximal cyclic subgroups
of free groups. The subword from just before the first letter through the
second could be replaced by at most one letter.

\smallskip\noindent
\emph{A finite test for the metric bound.}
Enumerate pairs consisting of a candidate list and an integer $K\ge1$. For an expansion $p$ write
$\ell(p)$ for its edge length. We will test
\begin{equation}\label{basic}
                  \ell(p)\le K\bigl(d(p_-,p_+)+1\bigr)
\end{equation}
on finitely many words. The following choices specify the test radius
before the test starts. Put
\[
        B=K(2M+4)+M,\qquad Q=B(2M+3).
\]
For this $Q$ take $L=2a$ as in the local test for
\eqref{comparison} and put $N=L+2$. Test \eqref{basic} for every relative geodesic
word of $U$ of at most $N$ letters in which every expanded peripheral
letter satisfies
\[
                 |c_i^m|_X\le T= \lceil C_0(2MN+2)\rceil .
\]
The alphabet in this test is finite and computable. For each $i$
and $b\in B_X(T)$ test $g_i b g_i^{-1}\in U$ by Magnus membership.
On success rewrite on $Y$ and test for a nonzero power of $z_i$
in the free group $U$. This gives exactly the allowable powers,
including their exponents. In particular, we have not assumed a
solution of the power problem in $P$.

Suppose that the test succeeds. Let $p$ be the expansion of any relative geodesic word of
$U$ of at most $N$ letters. Compare it with an ambient relative geodesic
$q$ with the same endpoints, of length $d_0$. Every peripheral edge
of $p$ longer than $T$ in the ordinary metric has a partner in the same
coset on $q$, by isolation on the loop $pq^{-1}$. The partners are
distinct and occur in order. Indeed, if $e$ precedes $f$ on $p$ but their
partners occur in reverse order, take the prefixes ending just before
$f$ and its partner and join their ends by at most one peripheral edge.
The edge $e$ is isolated on this loop of length at most $2MN+1$, a
contradiction.

Remove from $p$ the $r$ complete letter expansions containing these
large edges. Each remaining block satisfies \eqref{basic}, being the
expansion of a geodesic subword tested above. Its endpoints have relative
distance at most $M+1$ each from the corresponding ends of the intervening
interval on $q$. Indeed one travels to the matched edge within its expansion
and then within its coset. These intervals have total length at most $d_0$.
Since $r\le d_0$, summing gives
\[
        \ell(p)\le K\bigl(d_0+(2M+3)(r+1)\bigr)+Mr
                     \le B(d_0+1).
\]
A vertex subpath of length at most $L$ in the expansion of an
arbitrary relative geodesic of $U$ meets at most $N$ consecutive
letter expansions, since each has length at least one. Completing
the end letters changes the endpoint distance by at most $2M$.
Thus \eqref{comparison} holds locally with the chosen $Q$.
We obtain $\ell\le\lambda d+c$ on all vertex subpaths with
$\lambda=2Q$ and $c=(2Q+1)a$.

\smallskip\noindent
\emph{Termination.}
For a complete list the quasi-isometric embedding above and the
expansion bound $M$ give \eqref{basic} for some $K$, independently
of the radius of the test. We give also a direct argument to
explain why no quasiconvexity constant is required as input.

Let $\kappa$ be any such constant. For $u\in U$ write the successive
vertices of a relative geodesic from $1$ to $u$ as $u_j s_j$,
where $u_j\in U$, $|s_j|_X\le\kappa$ and the two end offsets are
$1$. For an ordinary edge the increment $u_j^{-1}u_{j+1}$ belongs
to a fixed finite set. For a peripheral edge it belongs to
\[
                U\cap s_j P s_{j+1}^{-1}.
\]
For each pair of offsets giving a nonempty set, choose one element
$h$ of that set. The set is $(U\cap s_j P s_j^{-1})h$.
Choose representatives up to $U$-conjugacy of the nontrivial
cyclic subgroups so obtained, with generators and conjugating
elements as above. There are only finitely many choices to make.
Each increment now has bounded length in the resulting relative
alphabet, since a power of a generator of an $O_i$ costs at most
one letter and the conjugating elements are fixed. Thus the
relative length of $u$ in $U$ is at most a constant times
$d(1,u)$. Multiplication by $M$ gives the required bound for
expansions of relative geodesics. This argument uses $\kappa$ only
to prove that a successful pair occurs in the enumeration.

Stop at the first successful pair. Every vertex of an expansion
lies within ordinary distance $M$ of $U$, by using the beginning
or end of its letter expansion. Apply the comparison proved above
to the expansion and an arbitrary relative geodesic in $H$ with
the same endpoints. Translating by elements of $U$ gives
\[
                   \kappa_U=M+D_{\lceil\max\{1,\lambda,c\}\rceil}.
\]
For the empty family this completes the proof.

\smallskip\noindent
\emph{The offset calculation.}
For $a\in A(s,t)$ take a relative geodesic of $U$ for $u=sat^{-1}$.
Its expansion has length at most $J=\lceil\lambda F+c\rceil$, where
$F=|s|_X+1+|t|_X$. Close it by the reverse of the path labelled
$sat^{-1}$, using shortest ordinary words for $s,t$, found by
the word problem. Every peripheral edge of
the expansion has ordinary length at most $C_0(J+F)$, except possibly
one in the coset of the edge labelled $a$. For $a=1$ there is no exception.
This follows from isolation and the absence of repeated cosets.

Enumerate all words of at most $J$ letters with the indicated bound,
using the ball procedure above, and test $s^{-1}ut\in P$. Also enumerate
the patterns with one unspecified power, $u=v z_i^m w'$, with all other
letters bounded as above. The exceptional edge can match the closing
edge only if
\[
                \alpha=s^{-1}v g_i\in P,\qquad
                \beta=g_i^{-1}w't\in P .
\]
Indeed the initial vertex $v g_i$ is in $sP$, giving the first
condition. The second follows from $a=\alpha c_i^m\beta\in P$.
Conversely, on passing both tests every integer $m$ gives
$\alpha c_i^m\beta\in A(s,t)$. In this case
\[
  P\cap s^{-1}Us
     =\alpha\bigl(P\cap g_i^{-1}Ug_i\bigr)\alpha^{-1}
     =\alpha\gp{c_i}\alpha^{-1},
  \qquad A(s,t)=\alpha\gp{c_i}\beta .
\]
For the first equality use $v\in U$ and $\alpha\in P$. For the
coset take the witness $\alpha\beta$ corresponding to $m=0$.
The enumeration may include nongeodesic words since the displayed
tests still give genuine witnesses. If no pattern passes, $A(s,t)$ is
the finite set found by the bounded search. A nonempty such set is a
singleton, since it is a coset of a subgroup of a torsion-free group.

Finally take $s=t=g$ for any $g$ for which $U\cap gPg^{-1}$ is
nontrivial. Then $A(g,g)$ is infinite, so a pattern must pass. Conjugating
the formula back gives $U\cap gPg^{-1}=vO_i v^{-1}$. Thus every list passing the test is complete. The
argument uses the full coset, since knowing a single witness for
$A(g,g)$ would give no information when that witness is $1$.
\end{proof}

\subsection{Order of the remaining computations}
\smallskip\noindent\emph{Mixed equations.}
Find a hierarchy as in Proposition~\ref{mixedol} by enumerating
finite sequences of HNN presentations ending in a free group.
At each step give a one-relator presentation of the base, two
Magnus subgroups $A,B$ given by subsets of the generators, and
maps $\sigma:A\to B$, $\sigma^{-1}:B\to A$ on their free bases.
Cyclically reduce the relator of the base. If it is nonempty,
check that each of the two subsets omits at least one generator
occurring in it. If it is empty, allow arbitrary subsets of the
free basis, as in Section~3.1. In both cases check that the maps
are mutually inverse. Include the isomorphisms, with
proofs as in Section~\ref{uniformC}, between each HNN presentation
and the presentation at this step, and between the terminal
presentation and a free group. Enumerate the finite proofs with the
presentations, so that each proposed sequence has a finite test.
Such a sequence exists by \cite[Theorem~4.13 and Remark~4.14]{OL}.
If the associated subgroups are given as $uAu^{-1}$ and $vBv^{-1}$,
use $u^{-1}tv$ in place of the stable letter $t$. Each base embeds
in the preceding group and hence is torsion-free.

Solve \eqref{mix} first in the terminal free group. Suppose that
it has already been solved in a base $H$. Transfer this algorithm
using the recorded changes of generators to the presentation of
$H$ in which $A,B$ are Magnus subgroups. Use this presentation
for Lemma~\ref{magnus}, even when $H$ is abstractly free.
If $P=H$, omit that lemma and use \eqref{mix} directly.
Otherwise Lemma~\ref{magnus} supplies the constants and the
finite tables in Lemma~\ref{double}, without using \eqref{mix}.
In both cases Lemma~\ref{double} gives \eqref{hit} at both
incidences. The rank bound is $\max\{1,\rk A\}$ by
Proposition~\ref{mixedol}. Lemma~\ref{mixedtree}(i) now solves
\eqref{mix} in the HNN extension. This completes the induction
along the hierarchy before any appeal to Theorem~\ref{powersmain}.

\smallskip\noindent\emph{The lists of Lemmas~\ref{lox} and~\ref{chain}.}
Use the induced cyclic generators for the parabolic entries. For a
loxodromic intersection enumerate $h$ in the ordinary ball of radius
$C+\kappa_U+\kappa_V$ from Lemma~\ref{lox}. Lemma~\ref{double} now decides $h\in UV$
and computes $U\cap hVh^{-1}$ in both coordinates. Outside $UV$ a
nontrivial such intersection is cyclic, so take its generator by free
group folding. Repetitions and extra valid cyclic entries are harmless.
Applying the inverse incidence isomorphisms to the lists gives
the list of Lemma~\ref{chain}. If $P=H$ all nonidentity elements
are parabolic and the cyclic generators alone suffice.
The extra ball and exponent bounds
in Proposition~\ref{period} are effective by Lemma~\ref{track} and
the computation of $\kappa_U$ above.

\smallskip\noindent\emph{The main induction.}
Start with the torsion-free case. Freely and cyclically reduce
the relator. An empty relator gives a free group. Test a nonempty
relator for primitivity by Whitehead's algorithm. For a primitive
relator complete it to a free basis and eliminate it. In both
cases apply Lemma~\ref{freecyc}.

For the remaining presentations use the lexicographic induction
of Section~\ref{deduction}. For two generators, find $\chi$ in
Lemma~\ref{band} by the Euclidean algorithm on the exponent sums,
using any primitive pair if both sums vanish. The two bases of
the finite graph and the changes of generators are computable by
reading paths. Use the shorter relator for the induction in $H$
and the splitting basis for the calculations with $A,B$.
Compute $J=A\cap B$ in both sets of coordinates as above and
construct $M$ as in Section~7.1. Use Lemma~\ref{freecyc},
Proposition~\ref{cyclic} or the independent search in
Section~\ref{uniformC} for $M$. Thus even when $M\cong G$, as
in Example~\ref{example}, we make no recursive call on $G$.
Proposition~\ref{step} now gives the required rules.

In higher rank, if $\pi(w)=2$, the folded graph calculation
produces the marked two-generator presentation of $P$ with
relator of no greater length. Even in case of equality the
second induction parameter decreases. Use induction in $P$ and
Lemma~\ref{relative} in $G$. If $\pi(w)>2$, apply
Lemma~\ref{relative} with the empty family. This proves
Theorem~\ref{powersmain}.

\smallskip\noindent\emph{Decision of conjugacy.}
A period test decides whether a nonempty cyclically reduced relator
is a proper power. If it is not, the group is torsion-free
\cite[Remark~2.9]{OL}. Test for identity by the word problem and
otherwise apply Theorem~\ref{powersmain} to the list $u,v$.
Lemma~\ref{module} decides whether $(1,1)$ and $(2,1)$ are connected.
An empty relator is dealt with in the same way.

Suppose the relator is a proper power. Newman's spelling theorem
\cite{New} gives a Dehn algorithm, since a nonempty reduced word
representing $1$ contains more than half of a cyclic conjugate of
the relator or its inverse. Hence the group is hyperbolic. Compute the integer
quadrilateral bound $C$ of Section~\ref{magdata} with the empty family.
Write $X$ for the resulting symmetric generating set and $m$
for the larger of the lengths of the two input words on $X$.
Form the finite graph with vertex set $B_X(3m+2C)$, joining $h$
to $x^{-1}hx$ for $x\in X$ whenever both vertices belong to the
ball. This graph is computable by the word problem.

A path from $u$ to $v$ gives a conjugacy. Conversely suppose
$ug=gv$. For $0\le i\le |g|_X$ let $g_i$ be the prefix of
length $i$ of a geodesic word for $g$. Consider the geodesic
quadrilateral with vertices $1,g,gv=ug,u$, using this word on
the sides from $1$ to $g$ and from $u$ to $ug$. If
$d_X(g_i,ug_j)\le C$, then $|i-j|\le m+C$, whence
\[
                 |g_i^{-1}ug_i|_X=d_X(g_i,ug_i)\le m+2C .
\]
If $g_i$ is within $C$ of $[1,u]$, then $i\le m+C$.
If it is within $C$ of $[g,gv]$, then $|g|_X-i\le m+C$.
In the first case use the prefix $g_i$ and in the second
write $g=g_i h_i$ and use $g_i^{-1}ug_i=h_i v h_i^{-1}$.
In both cases $|g_i^{-1}ug_i|_X\le3m+2C$. Thus the successive
conjugates give a path in the indicated finite graph. This
proves Theorem~\ref{main}.

\medskip
\paragraph{Acknowledgment.}
We used Chat GPT 6 Pro to explore examples and proof strategies,
check arguments and references, and revise the exposition.
The content of the paper was carefully checked by the authors
and the authors carry the full responsibility for the content of the paper.

\end{document}